\documentclass[12pt]{amsart}
\numberwithin{equation}{section}
\usepackage{amsmath,amsthm,amsfonts,amscd,eucal}

\usepackage{amssymb}
\newtheorem{thm}{Theorem}[section]
\newtheorem{lem}{Lemma}[section]
\newtheorem{cor}{Corollary}[section]
\newtheorem{prop}{Proposition}[section]

\newtheorem{ex}{Example}[section]

\begin{document}

\title[]
{On the norm of generalized derivations in $AW^*$-algebras}
\author{L\'aszl\'o Zsid\'o}
\address{L\'aszl\'o Zsid\'o\\
Dipartimento di Matematica\\
Universit\`{a} di Roma ``Tor Vergata''\\
Via della Ricerca Scientifica 1, 00133 Roma, Italy.}
\email{{\tt zsido@axp.mat.uniroma2.it}}
\begin{abstract}
\vskip 0.2cm

Our main goal is to produce formulas for the norm of an inner
generalized derivation of a general $AW^*$-algebra $M$,
which is a map of the form $\delta_{a ,b} : M\ni x\longmapsto ax-xb\in M$
with $a$ and $b$ in $M$. That will be done in the last Section 5.

New results are contained also in Section 1 and Section 4 : in
Section 1 a theory of abstract generalized derivations is developed, and
in Section 4 it is proved that the formula
\smallskip

\centerline{$\|\delta_{a ,b}\| =\min\limits_{\lambda\in\mathbb{C}}
( \| a-\lambda 1_{\! A}\| +\| b-\lambda 1_{\! A}\| )\;\! ,$}

\noindent known so far for $A$ a primitive unital $C^*$-algebra, holds actually for
each prime unital $C^*$-algebra $A\;\!$.
This will allow in Section 5 to prove formulas for the norm of an inner generalized derivation
of an $AW^*$-algebra $M$ without using the decomposition of $M$ in a continuous bundle
of primitive $C^*$-algebras (a deep theorem, due to H. Halpern for $W^*$-algebras, and
extended later by K. Sait\^o to $AW^*$-algebras), but remaining in the original framework
of J. G. Glimm of continuous bundles of prime $C^*$-algebras.

Sections 2 and 3 are of expository character:
in Section 2 the theory of $AW^*$-algebras is briefly delineated, and in Section 3
Glimm's decomposition of an $AW^*$-algebra in a continuous bundle of prime
$C^*$-algebras is presented, followed by a sketch of the proof of the
(not largely noticed) Halpern-Sait\^o
theorem, according to which the decomposition of Glimm is actually a decomposition
in a continuous field of primitive $C^*$-algebras.

\vskip.5cm
\noindent
{\bf Mathematics Subject Classification}: 46L05, 46L57, 47B47.\\
{\bf Key words}: $C^*$-algebras, $AW^*$-algebras, Glimm ideals, generalized derivations
\end{abstract}

\maketitle

\section{Generalized derivations}

A {\it derivation} of a $C^*$-algebra $A$ is a linear map $\delta : A\longrightarrow A$ satisfying
\begin{equation*}
\delta (xy)=\delta (x) y + x \delta (y)\;\! ,\qquad x\;\! ,y\in A\;\! .
\end{equation*}
An {\it inner derivation} of $A\;\!$, defined by some $a\in A\;\!$, is the derivation
\begin{equation*}
\delta_a : A\ni x\longmapsto ax - xa\in A\;\! .
\end{equation*}
As proved by S. Sakai (\cite{S2}) and R. V. Kadison (\cite{K2}), every derivation of a $W^*$-algebra is inner.
Eight years later, W. B. Arveson gave a new proof for this result (\cite{Arv}). His method was used
by D. Olesen to prove that every derivation of an arbitrary $AW^*$-algebra is inner (\cite{O}).


Usually, a generalized derivation of a $C^*$-algebra $A$ is defined as a mapping of the form
\begin{equation}\label{inn.gen.der}
\delta_{a ,b} : A\ni x\longmapsto ax - xb\in A
\end{equation}
with $a\;\! ,b\in A\;\!$.

We will call {\it generalized derivation} of  a $C^*$-algebra $A\;\!$, associated to an ordered pair
$(\delta_1\;\! ,\delta_2)$ of derivations of $A\;\!$, a linear mapping $\delta_{12} : A\longrightarrow A$
which satisfies the condition
\begin{equation}\label{gen.der}
\delta_{12} (xy)=\delta_{12} (x) y + x \delta_2 (y)=\delta_1 (x) y + x \delta_{12} (y)\;\! ,\qquad x\;\! ,y\in A\;\! .
\end{equation}
Clearly, a map of the form (\ref{inn.gen.der}) satifies (\ref{gen.der}) with $\delta_1=\delta_a$ and
$\delta_2=\delta_b\;\!$, we will call it {\it inner generalized derivation.}

If $\delta_{12}$ is a generalized derivation of $A\;\!$, associated to the derivations $(\delta_1\;\! ,\delta_2)\;\!$,
then the formula
\begin{equation}\label{symm}
\delta_{21}(x):=\delta_1(x) +\delta_2(x) -\delta_{12}(x)\;\! ,\qquad x\in A
\end{equation}
defines a generalized derivation associated to $(\delta_2\;\! ,\delta_1)\;\!$. Indeed, for any $x\;\! ,y\in A$,
we have
\begin{equation}\label{gen.der1}
\begin{split}
&\delta_{21}(xy)\! \\
\overset{\rm (\ref{gen.der})}{=}&\big(\delta_1(x) y+x \delta_1(y)\big)\! +\!\big(\delta_2(x) y+
x \delta_2(y)\big)\! -\!\big( \delta_{12} (x) y + x \delta_2 (y)\big) \\
=\;& \big( \delta_1(x) +\delta_2(x) -\delta_{12} (x) \big) y +x \delta_1(y)
= \delta_{21}(x) y +x \delta_1(y)\;\! ,
\end{split}
\end{equation}
and
\begin{equation}\label{gen.der2}
\begin{split}
&\delta_{21}(xy)\! \\
\overset{\rm (\ref{gen.der})}{=}&\big(\delta_1(x) y+x \delta_1(y)\big)\! +\!\big(\delta_2(x) y+
x \delta_2(y)\big)\! -\!\big( \delta_1 (x) y + x \delta_{12} (y) \big) \\
=\;& \delta_2(x) y+ x \big( \delta_1(x) +\delta_2(x) -\delta_{12} (x) \big)
= \delta_2(x) y+ x \delta_{21}(y)\;\! .
\end{split}
\end{equation}
We will call $\delta_{21}$ the generalized derivation {\it symmetric to} $\delta_{12}\;\!$.
Clearly, \\ the generalized derivation symmetric to $\delta_{a,b}\;\! , a\;\! ,b\in A\;\!$, is $\delta_{b,a}\;\!$.

\begin{prop}\label{2x2}
Let $A$ be a $C^*$-algebra, and $\delta_1\;\! ,\delta_{12}\;\! ,\delta_{21}\;\! ,\delta_2$ linear maps
$A\longrightarrow A\;\!$. Then the following statements are equivalent$\;\! :$
\begin{itemize}
\item[(i)] $\delta_1$ and $\delta_2$ are derivations of $A\;\!$, $\delta_{12}$ is a generalized derivation
of $A\;\!$, associated to $(\delta_1\;\! ,\delta_2)\;\!$, and $\delta_{21}$ is the generalized derivation symmetric
to $\delta_{12}\;\!$.
\item[(ii)] The map
\begin{equation}\label{matr}
M_2(A)\ni \left( \begin{array}{cc} x_{11} & x_{12} \\
x_{21} & x_{22}\end{array} \right) \longmapsto
\left( \begin{array}{ll} \delta_1(x_{11}) & \delta_{12}(x_{12}) \\
\delta_{21}(x_{21}) & \delta_2(x_{22})\end{array} \right)\in M_2(A)\;\! ,
\end{equation}
where $M_2(A)$ denotes the $C^*$-algebra of the $2\times 2$ matrices over $A\;\!$, is a
derivation of $M_2(A)\;\!$.
\end{itemize}
\end{prop}

\begin{proof}
For (ii)$\;\!\Rightarrow$(i) we
assume that the map (\ref{matr}) is a derivation. That means that, for every
$x_{jk}\;\! ,y_{jk}\in A\;\! , 1\leq j\;\! ,k\leq 2\;\!$,
\begin{equation*}
\begin{split}
&\left( \begin{array}{ll} \delta_1(x_{11}y_{11} +x_{12}y_{21}) &
\delta_{12}(x_{11}y_{12} +x_{12}y_{22}) \\
\delta_{21}(x_{21}y_{11} +x_{22}y_{21}) &
\delta_2(x_{21}y_{12} +x_{22}y_{22})\end{array} \right) \\
=\;&\left( \begin{array}{ll} \delta_1(x_{11}) & \delta_{12}(x_{12}) \\
\delta_{21}(x_{21}) & \delta_2(x_{22})\end{array} \right)\!
\left( \begin{array}{cc} y_{11} & y_{12} \\
y_{21} & y_{22}\end{array} \right) \\
&\hspace{1.27 cm}+\left( \begin{array}{cc} x_{11} & x_{12} \\
x_{21} & x_{22}\end{array} \right)\!
\left( \begin{array}{ll} \delta_1(y_{11}) & \delta_{12}(y_{12}) \\
\delta_{21}(y_{21}) & \delta_2(y_{22})\end{array} \right) ,
\end{split}
\end{equation*}
that is
\begin{equation}\label{11}
\begin{split}
&\delta_1(x_{11}y_{11} +x_{12}y_{21}) \\
=\;&\delta_1(x_{11}) y_{11} +\delta_{12}(x_{12}) y_{21} +x_{11}\delta_1(y_{11}) +x_{12}\delta_{21}(y_{21})\;\! ,
\end{split}
\end{equation}
\begin{equation}\label{12}
\begin{split}
&\delta_{12}(x_{11}y_{12} +x_{12}y_{22}) \\
=\;&\delta_1(x_{11}) y_{12} +\delta_{12}(x_{12}) y_{22} +x_{11}\delta_{12}(y_{12}) +x_{12}\delta_2(y_{22})\;\! ,
\end{split}
\end{equation}
\begin{equation}\label{21}
\begin{split}
&\delta_{21}(x_{21}y_{11} +x_{22}y_{21}) \\
=\;&\delta_{21}(x_{21}) y_{11} +\delta_2(x_{22}) y_{21} +x_{21}\delta_1(y_{11}) +x_{22}\delta_{21}(y_{21})\;\! ,
\end{split}
\end{equation}
\begin{equation}\label{22}
\begin{split}
&\delta_2(x_{21}y_{12} +x_{22}y_{22}) \\
=\;&\delta_{21}(x_{21}) y_{12} +\delta_2(x_{22}) y_{22} +x_{21}\delta_{12}(y_{12}) +x_{22}\delta_2(y_{22})\;\! .
\end{split}
\end{equation}

Taking in (\ref{11}) $x_{12}=0\;\!$, we deduce that $\delta_1$ is a derivation.
Similarly, \\ taking in (\ref{22}) $x_{21}=0\;\!$, we obtain that $\delta_2$ is a derivation.

Now (\ref{12}) implies with $x_{11}=0$
\begin{equation*}
\delta_{12}(x_{12}y_{22}) =\delta_{12}(x_{12}) y_{22} +x_{12}\delta_2(y_{22})\;\! ,
\end{equation*}
while with $x_{12}=0\;\!$,
\begin{equation*}
\delta_{12}(x_{11}y_{12}) =\delta_1(x_{11}) y_{12} +x_{11}\delta_{12}(y_{12})\;\! .
\end{equation*}
Therefore $\delta_{12}$ ia a generalized derivation associated to $(\delta_1\;\! ,\delta_2)\;\!$.

Using (\ref{21}) in a similar way, we deduce also that $\delta_{21}$ ia a generalized derivation associated to
$(\delta_2\;\! ,\delta_1)\;\!$.

It remains only to show that $\delta_{21}$ is symmetric to $\delta_{12}\;\!$, that is
\begin{equation}\label{symmetry}
\delta_{12}(y) +\delta_{21}(y) =\delta_1(y) +\delta_2(y)\;\! ,\qquad y\in A\;\! .
\end{equation}
For, applying (\ref{11}) with $x_{11}=0\;\!$, we obtain for any $x\equiv x_{12}$ and $y\equiv y_{21}$
in $A$
\begin{equation*}
\delta_1(xy) =\delta_{12}(x) y +x\delta_{21}(y)\;\! ,
\end{equation*}
and, successively,
\begin{equation*}
\delta_1(x) y +x\delta_1 (y) =\delta_{12}(x) y +x\delta_{21}(y)\;\! ,
\end{equation*}
\begin{equation*}
\begin{split}
\delta_1(x) y =\;& \delta_{12}(x) y +x\delta_2(y) +x \big( \delta_{21}(y) -\delta_1(y) -\delta_2(y)\big) \\
\overset{\rm (\ref{gen.der})}{=}&\delta_1(x)y +x\delta_{12}(y) +x \big( \delta_{21}(y) -\delta_1(y) -\delta_2(y)\big)\;\! , \\
0 =\;& x \big( \delta_{12}(y) +\delta_{21}(y) -\delta_1(y) -\delta_2(y)\big)\;\! .
\end{split}
\end{equation*}
Since $x\in A$ is here arbitrary, we conclude that (\ref{symmetry}) holds true.
\smallskip

For (i)$\;\!\Rightarrow$(ii) we have to prove that (i) implies (\ref{11}), (\ref{12}), (\ref{21}) and (\ref{22})
for all $x_{jk}\;\! ,y_{jk}\in A\;\! , 1\leq j\;\! ,k\leq 2\;\!$.

Since $\delta_1$ is a derivation, we have
\begin{equation*}
\delta_1(x_{11}y_{11}) =\delta_1(x_{11}) y_{11} +x_{11}\delta_1(y_{11})
\end{equation*}
and
\begin{equation*}
\begin{split}
\delta_1(x_{12}y_{21}) =\;& \delta_1(x_{12}) y_{21} +x_{12}\delta_1(y_{21}) \\
=\;& \big(\delta_1(x_{12}) y_{21} +x_{12}\delta_{12}(y_{21})\big) -x_{12}\delta_{12}(y_{21}) +x_{12}\delta_1(y_{21}) \\
\overset{\rm (\ref{gen.der})}{=}&\big(\delta_{12}(x_{12}) y_{21} +x_{12}\delta_2(y_{21})\big) -x_{12}\delta_{12}(y_{21})
+x_{12}\delta_1(y_{21}) \\
=\;&\delta_{12}(x_{12}) y_{21} +x_{12} \big( \delta_1(y_{21}) +\delta_2(y_{21}) -\delta_{12}(y_{21}) \big) \\
=\;&\delta_{12}(x_{12}) y_{21} +x_{12} \delta_{21}(y_{21})\;\! .
\end{split}
\end{equation*}
The sum of the above two equalities is (\ref{11}).

The proof of (\ref{22}) is completely similar: we have to add the equalities
\begin{equation*}
\delta_2(x_{22}y_{22}) =\delta_2(x_{22}) y_{22} +x_{22}\delta_2(y_{22})
\end{equation*}
and
\begin{equation*}
\begin{split}
\delta_2(x_{21}y_{12}) =\;& \delta_2(x_{21}) y_{12} +x_{21} \delta_2(y_{12}) \\
=\;& \big(\delta_2(x_{21}) y_{12} +x_{21} \delta_{21}(y_{12})\big) -x_{21} \delta_{21}(y_{12}) +x_{21} \delta_2(y_{12}) \\
\overset{\rm (\ref{gen.der})}{=}&\big(\delta_{21}(x_{21}) y_{12} +x_{21} \delta_1(y_{12})\big)
-x_{21} \delta_{21}(y_{12}) +x_{21} \delta_2(y_{12}) \\
=\;&\delta_{21}(x_{21}) y_{12} +x_{21} \big(  \delta_1(y_{12}) +\delta_2(y_{12}) - \delta_{21}(y_{12}) \big) \\
=\;&\delta_{21}(x_{21}) y_{12} +x_{21} \delta_{12}(y_{12})\;\! .
\end{split}
\end{equation*}

Finally, (\ref{12}) is the sum of the equalities
\begin{equation*}
\begin{split}
\delta_{12}(x_{11}y_{12}) \overset{\rm (\ref{gen.der})}{=}&\delta_1(x_{11}) y_{12} +x_{11}\delta_{12}(y_{12})\;\! , \\
\delta_{12}(x_{12}y_{22}) \overset{\rm (\ref{gen.der})}{=}&\delta_{12}(x_{12}) y_{22} +x_{12}\delta_2(y_{22})\;\! ,
\end{split}
\end{equation*}
and (\ref{21}) the sum of
\begin{equation*}
\begin{split}
\delta_{21}(x_{21}y_{11})\overset{\rm (\ref{gen.der1})}{=}&\delta_{21}(x_{21}) y_{11} +x_{21}\delta_1(y_{11}) \;\! , \\
\delta_{21}(x_{22}y_{21})\overset{\rm (\ref{gen.der2})}{=}&\delta_2(x_{22}) y_{21} +x_{22}\delta_{21}(y_{21})\;\! .
\end{split}
\end{equation*}
\end{proof}

Every generalized derivation of an $AW^*$-algebra is inner:

\begin{cor}
Let $\delta_{12}$ be a generalized derivation of  an $AW^*$-algebra $M\;\!$, associated to the
pair $(\delta_1\;\! ,\delta_2)$ of derivations of $M\;\!$.
Then there are elements $a\;\! ,b\in M$ such that $\delta_1=\delta_a\;\!$, $\delta_2=\delta_b$ and
$\delta_{12}=\delta_{a,b}\;\!$.
\end{cor}

\begin{proof}
Let $\delta_{21}$ be the generalized derivation of $M$ symmetric to $\delta_{12}\;\!$.
By Proposition \ref{2x2}, the map (\ref{matr}) is a derivation of $M_2(M)\;\!$.
Since $M_2(M)$ is still an $AW^*$-algebra (see \cite{Berb1}, or \cite{Berb2}, \S$\;\!$62, Corollary 1),
this derivation is inner according to the theorem of D. Olesen. In other words, there exist
$a\;\! ,b\;\! ,c\;\! ,d\in M$ such that
\begin{equation*}
\left(\! \begin{array}{ll} \delta_1(x_{11}) & \delta_{12}(x_{12}) \\
\delta_{21}(x_{21}) & \delta_2(x_{22})\end{array}\! \right)
=\left(\! \begin{array}{cc} a & c \\ d & b\end{array}\! \right)\!
\left(\! \begin{array}{cc} x_{11} & x_{12} \\ x_{21} & x_{22}\end{array}\! \right)
- \left(\! \begin{array}{cc} x_{11} & x_{12} \\ x_{21} & x_{22}\end{array}\! \right)\!
\left(\! \begin{array}{cc} a & c \\ d & b\end{array}\! \right)
\end{equation*}
for all $x_{jk}\in A\;\! , 1\leq j\;\! ,k\leq 2\;\!$.

In particular, $\delta_1(x_{11}) =a x_{11} +c x_{21} -x_{11} a -x_{12} d$ for all
$x_{11}\;\! ,x_{12}\;\! ,x_{21}$ in $M$. Taking $x_{11}=x_{12}=0\;\!$, we deduce that
$c x_{21}=0$ for all $x_{21}\in M$, hence $c=0\;\!$. Similarly, we must have
$x_{12} d=0$ for all $x_{12}\in M$, hence also $d=0\;\!$.

Consequently we have, for every $x_{jk}\in A\;\! , 1\leq j\;\! ,k\leq 2\;\!$,
\begin{equation*}
\left(\! \begin{array}{ll} \delta_1(x_{11}) & \delta_{12}(x_{12}) \\
\delta_{21}(x_{21}) & \delta_2(x_{22})\end{array}\! \right)
=\left(\! \begin{array}{cc} a & 0 \\ 0 & b\end{array}\! \right)\!
\left(\! \begin{array}{cc} x_{11} & x_{12} \\ x_{21} & x_{22}\end{array}\! \right)
- \left(\! \begin{array}{cc} x_{11} & x_{12} \\ x_{21} & x_{22}\end{array}\! \right)\!
\left(\! \begin{array}{cc} a & 0 \\ 0 & b\end{array}\! \right) ,
\end{equation*}
that is
\begin{equation*}
\begin{split}
\delta_1(x_{11}) =a x_{11} -x_{11} a\;\! ,&\quad \delta_2(x_{22}) =b x_{22} -x_{22} b\;\! , \\
\delta_{12}(x_{12}) =a x_{12} -x_{12} b\;\! ,&\quad \delta_{21}(x_{21}) =b x_{21} -x_{21} a\;\! .
\end{split}
\end{equation*}
\end{proof}

In the pioneer work \cite{St} of J. G. Stampfli it was proved that, for $M$ the $W^*$-algebra
$B(H)$ of all bounded linear operators on a (non-zero, complex) Hilbert space $H$, denoting
by $1_H$ the identity operator on $H$, we have for every $a\in M$
\medskip

\centerline{$\| \delta_a\| =2 \min\limits_{\lambda\in\mathbb{C}} \| a-\lambda 1_H\|$}
\smallskip

\noindent (in addition it is proved that the above minimum is reached in a unique $\lambda_0$).
This result was extended by  P. Gajendragadkar to $W^*$-algebras with separable preduals
(\cite{Ga}), and afterwards by L. Zsid\'o to arbitrary $W^*$-algebras (\cite{Z1}):
for $M$ a $W^*$-algebra with centre $Z(M)$ and $a\in M$,
\begin{equation}\label{norm}
\|\delta_a\| =2\! \min\limits_{z\in Z(M)} \| a-z\|\;\! .
\end{equation}
Both proofs are using reduction to the result of Stampfli, in the case of separable
preduals by using the classical reduction theory of von Neumann, while in the general case
by using a remarcable result of H. Halpern, yielding an appropriately continuous decomposition
of an arbitrary $W^*$-algebra in primitive quotients (\cite{H}, Theorem 4.7).
A weaker form of this result (decomposition in prime quotients) enabled to Halpern the extension
of the formula (\ref{norm}) to the $AW^*$-algebras (\cite{H2}, see also \cite{E}, Corollary 4.8).
We notice also the treatment of M. Mathieu (\cite{M}, Corollary 3.7 and Corollary 3.8) by using
the Haagerup tensor product norm.

Concerning the norm of generalized derivations, we have to go back again to Stampfli:
he proved in \cite{St} that, for $a\;\! ,b\in B(H)\;\!$,
\medskip

\centerline{$\| \delta_{a,b}\| =\min\limits_{\lambda\in\mathbb{C}} ( \| a-\lambda 1_H\| +\| b-\lambda 1_H\| )$}
\smallskip

\noindent (he noticed that, for $a\neq b\;\!$, the above minimum is not always reached in
a unique $\lambda_0it $).
At first glance one could think that also in the case of any $W^*$-algebra 
$M$ and $a\;\! ,b\in M$, similarly to (\ref{norm}), we have the formula
\begin{equation}\label{formula}
\| \delta_{a,b}\| =\min\limits_{z\in Z(M)} ( \| a-z\| +\| b-z\| )\;\! .
\end{equation}
Unfortunately, this is not true in general, even in the case of a finite-dimensional $M$ (see our
Example \ref{ex1}).
Nevertheless, in a recent paper of A. Ber, J. Huang and F. Sukochev a formula was proved
for the norm $\|\delta_{a ,b}\|$ in the framework of Halpern's decomposition of $M$
in primitive quotients (\cite{BHS}, Theorem 1.5).
Our main goal in this paper is to extend this approach to the case of general
$AW^*$-algebras.

\section{$AW^*$-algebras}

\subsection{Generalities}

$AW^*$-algebras were introduced by I. Kaplansky (\cite{Ka1}) by attempting to find an intrinsic characterization
of the von Neumann algebras, that is of the strong operator closed $*$-subalgebras of the $*$-algebra $B(H)$
of all bounded linear operators on some Hilbert space $H$, containing the identity operator $1_H\;\!$.
An $AW^*$-algebra is, as defined by Kaplansky, a $C^*$-algebra $M$ such that
\begin{itemize}
\item[(A)] Each family of mutually orthogonal projections in $M$ has a least upper bound in the partially
ordered set of all projetions in $M$;
\item[(B)] Each maximal abelian self-adjoint subalgebra (MASA) of $M$ is generated as $C^*$-subalgebra
by its projections.
\end{itemize}
Condition (B) can be replaced with the so called {\it Spectral Axiom} (see \cite{S-Z}, Section 9.1):
\begin{itemize}
\item[(S)] For each $0\leq a\in M$ and scalars $0<\lambda <\mu\;\!$, there exists a \\
projection $e\in M$, commuting with $a\;\!$, such that
\smallskip

\centerline{$e\geq \lambda e\;\! ,\qquad a (1_M-e) \leq \mu (1_M-e)\;\! .$}
\end{itemize}
We notice that every $AW^*$-algebra $M$ is unital: the least upper bound of a maximal family of mutually
orthogonal projections is a unit of $M$.

An $AW^*$-subalgebra of an $AW^*$-algebra $M$ is a $C^*$-subalgebra $N$ of $M$, satisfying the spectral
axiom (S) and such that, for any family of mutually orthogonal projections in $N$, its least upper bound
belongs to $N$ (see \cite{S-Z}, Section 9.19). The centre and every MASA of an $AW^*$-algebra $M$ are
(commutative) $AW^*$-subalgebras of $M$.

A $C^*$-algebra $M$ is called {\it monotone complete} if every norm-bounded, upward directed family in the
self-adjoint part $M_h:=\{ a\in M ; a^*=a\}$ of $M$ has a least upper bound in $M_h\;\!$.
Each monotone complete $C^*$-algebra is an $AW^*$-algebra (see e.g. \cite{S-Z}, Proposition 9.22).
The inverse implication holds for commutative $C^*$-algebras (see e.g. \cite{S-Z}, Proposition 1/9.26)
and it is a still open question in the general case.
\smallskip

Basic characterizations of $AW^*$-algebras emerge from the equivalence of the following statements
concerning a $C^*$-algebra $M$:
\begin{itemize}
\item[(1)] $M$ ia an $AW^*$-algebra.
\item[(2)] for every $\emptyset\neq S\subset M$, there exists a projection $e\in M$ such that the
right annihilator $\{ x\in M ; ax=0\text{ for all }a\in S\}$ of $S$ is the right principal ideal $e M$.
\item[(3)] Every MASA of $M$ is a (commutative) $AW^*$-algebra.
\end{itemize}
(For (1)$\Longleftrightarrow$(2) see \cite{Ka1}, Theorem 2.3, or \cite{S-Z}, Proposition 1/9.20,
while for (1)$\Longleftrightarrow$(3) see \cite{Ka1}, Theorem 2.4, or \cite{S-Z}, Proposition 1/9.25.)
\smallskip

Each von Neumann algebra is an $AW^*$-algebra.
The initial hope of Kaplansky was to obtain in terms of the $AW^*$-algebras
an intrinsic algebraic characterization of the von Neumann algebras.

In the same year as $AW^*$-algebras were introduced,
J. Dixmier found examples of commutative $AW^*$-algebras which are not
$*$-isomorphic to von Neumann algebras (see \cite{D1}, Section 7).
Thus the conjecture of Kaplansky became: Each $AW^*$-algebra, whose centre is a
$W^*$-algebra, is actually a $W^*$-algebra. This was proved by Kaplansky in the
case of type I $AW^*$-algebras (see \cite{Ka2}, Theorem 2).

It turned out that Kaplansky's conjecture does not hold for type III $AW^*$-algebras.
Namely, J. Dyer (\cite{Dy}) and O. Takenouchi (\cite{Tak1}, \cite{Tak2})  have produced
type III $AW^*\!$-factors which are not $W^*$-algebras (for details and additional material
see \cite{Sa1}).

It is still an open question, whether Kaplansky's conjecture holds for type II $AW^*\!$-algebras,
in particular, whether any type II${}_1$ $AW^*\!$-factor is actually a $W^*$-factor.
A partial solution was given by U. Haagerup who proved that each type II${}_1$ $AW^*\!$-factor,
generated as an $AW^*$-algebra by an exact unital $C^*$-subalgebra, is a $W^*$-factor
(\cite{Ha}, Corollary 5.13).

We notice that finite $AW^*$-algebras are particularly useful when \\ working with quasitraces on $C^*$-algebras:
a quasitrace on a $C^*$-algebra $A$ is a function $\tau : A\longrightarrow\mathbb{C}$ which satisfies
the conditions
\begin{itemize}
\item[(i)] $\tau (x^*x)=\tau (x\;\! x^*)\geq 0\;\! ,\qquad x\in A\;\! ,$
\item[(ii)] $\tau (a+ib)=\tau (a)+i \tau (b)$ for $a\;\! ,b\in A_h\;\! ,$
\item[(iii)] $\tau$ is linear on every commutative $C^*$-subalgebra of $A$
\end{itemize}
(roughly speaking, quasitraces are "tracelike functionals whose linearity is assumed only on the commutative
$C^*$-subalgebras").
$2$-quasitraces on a $C^*$-algebra $A$ are quasitraces which extend to quasitraces on the
$2\times 2$-matrices over $A\;\!$. Every quasitrace on an $AW^*$-algebra is a $2$-quasitrace
(see \cite{BH}, Corollary II.1.10) and every $2$-quasitrace on a $C^*$-algebra $A$ extends
to a quasitrace on some appropriately defined "enveloping $AW^*$-algebra" of $A$ (see \cite{BH},
Corollary II.2.4).

Kaplansky's conjecture (every type II${}_1$ $AW^*\!$-factor is a $W^*$-factor)
is equivalent with the statement that every $2$-quasitrace on a $C^*$-algebra is a trace.
Correspondingly, Haagerup's partial solution is equivalent with the statement that every $2$-quasitrace on
an exact unital $C^*$-algebra is a trace (\cite{Ha}, Theorem 5.11).

By the way, an intrinsic (that is space free) characterization of the von Neumann algebras was found by S. Sakai
(see \cite{S1}): the von \\ Neumann algebras are, up to $*$-isomorphism, the $C^*$-algebras
which are dual Banach spaces.

\subsection{Commutative $AW^*$-algebras}

Let us start with some historical comments concerning the disconnectedness of topological spaces.
In a paper dealing with the characterization of special Boolean rings, M. H. Stone has proved that
a Boolean ring is totally multiplicative if and only if its representative topological space has the property
that any two disjoint open sets have disjoint closures (see \cite{Sto1}, Theorem 4.7 and Definition 4.1),
what is equivalent with saying that the closure of each open set is still open (hence clopen = closed and open).
He noticed that this property means an "extreme of disconnectedness", suggesting in this way the
current terminology of extremally disconnected topological space: a topological space $\Omega$
is called {\it extremally disconnected} if the closure of every open subset of $\Omega$ is clopen
(see in the early paper \cite{He}, Definition 16 and Theorem 37, or in monography \cite{Eng}, the definition before
Theorem 6.2.25 on page 368).


Following J. Dixmier (see \cite{D1}), extremally disconnected, compact Hausdorff topological spaces are
usually called {\it stonian spaces}.

Let $\Omega$ be a stonian space.

We say that two subets $E ,F\subset \Omega$ are equivalent, and set $E\sim F$,
if the symmetric difference $E\Delta F:=(E\backslash F)\cup (F\backslash E)$ is of {\it first category}
(or {\it meagre}), that is contained in a countable union of closed sets with empty interior.
Equivalently, $E\sim F$ whenever the characteristic functions $\chi_{\substack{ {} \\ E}}$ and
$\chi_{\substack{ {} \\ F}}$ are equal on the complement of a set of first category, called a set of
{\it second category}. $\Omega$ being extremally disconnected, each open subset of $\Omega$ is
equivalent to some clopen set (its closure). It is easy to see that
\medskip

\centerline{$\{ E\subset\Omega ; E\sim F\text{ for a clopen }F\subset \Omega\}$}
\medskip

\noindent is a $\sigma$-algebra. Since it contains all open sets, it mut contain all Borel subsets of $\Omega\;\!$.
In other words, each Borel subset $E\subset \Omega$ is equivalent to a clopen subset $F\subset \Omega\;\!$.
%
%
By the Baire category theorem (see e.g. \cite{Eng}, Theorem 3.9.3), second category subsets of a
stonian space are dense, hence the above clopen set $F$ is uniquely determined by $E$.
In terms of characteristic functions this means:
\begin{equation}\label{Borel-set}
\begin{split}
&\text{for each Borel characteristic function }f\text{ on }\Omega\;\! ,\text{ there is} \\
&\text{a unique continuous characteristic function }\rho (f)\text{ on }\Omega\;\! , \\
&\text{which is equal to }f\text{ on a set of second category.}
\end{split}
\end{equation}
It is possible to pass in (\ref{Borel-set}) from characteristic functions to arbitrary ones (see
\cite{B}, Theorem 8.15, or \cite{Z2}, Theorem II.1.3):

\begin{prop}\label{Borel-fct}
For every bounded Borel $(\!$complex$)$ function $f$ on a stonian space $\Omega\;\!$,
there exists a unique continuous $(\!$complex$)$ function $\rho (f)$ on $\Omega\;\!$, such
that $\{ t\in\Omega ; f(t)\neq \rho (f)(t) \}\!$ is a set of first category $($that is $f\!$ and $\rho (f)$ are equal
on a set of second category $\! )$.
\end{prop}

A direct consequence is that the commutative $AW^*$-algebras are in one-to-one correspondence
with the stonian spaces (see \cite{Sto2}, Theorem 14, or \cite{B}, Theorem 7.17, or \cite{Z2}, Corollary II.1.4):

\begin{cor}\label{comm.AW}
For a commutative $C^*$-algebra $Z$ are equivalent$\;\! :$
\begin{itemize}
\item[\rm (i)] $Z$ is an $AW^*$-algebra.
\item[\rm (ii)] $Z$ is monotone complet.
\item[\rm (iii)] The Gelfand spectrum $\Omega (Z)\!$ of $Z$ is a stonian space.
\end{itemize}
\end{cor}

Stonian spaces constitute a remarkable class in the category of the compact Hausdorff topological
spaces and continuous maps: they are the projective objects in this category.
This means that a compact Hausdorff topological space $\Omega$ is stonian if and only if satisfies
the condition
\begin{itemize}
\item[(P)] For $X$ and $Y$ compact Hausdorff topological spaces, $f : X\rightarrow Y$ a
surjective continuous map, and $g : \Omega\rightarrow Y$ a continuous map, there
exists a continuous map $s : \Omega\rightarrow Y$ such that $g=f\circ s\;\!$:
\begin{equation}\label{diagr}
\begin{array}{ccc}
\Omega & \overset{\exists s}{\longrightarrow} & {X\qquad\qquad} \\
 & \overset{\;\; g}{\searrow} & \downarrow {}^{f\text{ surjective}} \\
 &  & {Y\qquad\qquad}
\end{array}
\end{equation}
\end{itemize}

Property (P) of the stonian spaces is equivalent with the next continuous selection principle:

\begin{thm}\label{sel}
Let $\Omega$ be a stonian space. If $X$ is a compact Hausdorff topological space, and
$f : X\longrightarrow\Omega$ a surjective continuous map, then there exists a continuous map
$s : \Omega\rightarrow Y$ such that $f\big( s(t)\big) =t\;\! ,t\in\Omega\;\! .$
\end{thm}

Indeed, Theorem \ref{sel} is (P) with $g$ the identity map of $\Omega\;\!$.

Conversely, let us assume that Theorem \ref{sel} holds. If $X ,Y ,f ,g$ are as in (P),
then the subset $\{ (t ,x) ; t\in\Omega\;\! ,x\in X , g(t)=f(x)\}\subset \Omega\times X$
is compact and $(t ,x) \longmapsto t$ is a continuous map from it onto $\Omega\;\!$, hence,
according to Proposition \ref{sel}, there exists a continuous map
\medskip

\centerline{$\Omega\ni t\longrightarrow \big( t ,s(t)\big)\in \{ (t ,x) ; t\in\Omega\;\! ,x\in X , g(t)=f(x)\}\;\! .$}
\medskip

\noindent Then $s : \Omega\ni t\longmapsto s(t)\in X$ is a map such that the diagram
(\ref{diagr}) is commuting.

The projectiveness of the stonian spaces, that is Theorem \ref{sel}, is due to A. M. Gleason
(\cite{Gl}) and M. Hasumi (\cite{Has}) (see also \cite{B}, Theorem 7.4 and \cite{Z2}, II.1.10).
\smallskip

Let $\Omega$ be a stonian space and let $C(\Omega )$ denote the $C^*$-algebra of all
continuous complex functions on $\Omega\;\!$.
By Corollary \ref{comm.AW}, $C(\Omega )$ is monotone complete.
A Radon measure $\mu$ on $\Omega$ (that is a finite, regular, positive measure on the
$\sigma$-algebra of all Borel subsets of $\Omega$) is called {\it normal} if, for every norm-bounded,
upward directed family $(f_{\iota})_{\iota}$ in $C(\Omega )_h\;\!$, denoting its least upper bound in
$C(\Omega )_h$ by $\bigvee\limits_{\iota}\! f_{\iota}\;\!$, we have
\smallskip

\centerline{$\displaystyle \int\! \big( \bigvee\limits_{\iota}\! f_{\iota}\big) {\rm d}\mu =
\sup\limits_{\iota} \int\! f_{\iota} {\rm d}\mu\;\! .$}
\smallskip

\noindent For a Radon measure $\mu$ on $\Omega$ are equivalent:
\begin{itemize}
\item[(1)] $\mu$ is normal;
\item[(2)] for each closed subset $F\subset\Omega$ with empty interior we have \\ $\mu (F)=0\;\!$;
\item[(3)] for each Borel set $E\subset\Omega$ of first category we have $\mu (E)=0\;\!$;
\item[(4)] for each Borel set $E\subset\Omega\;\!$, denoting its interior by $\mathring{E}$ 
and its closure by $\overline{\! E}\;\!$, we have $\mu (\mathring{E})=\mu (\overline{\! E})$
\end{itemize}
(see \cite{D1}, Proposition 1 and Corollary of Proposition 2, or \cite{B}, Theorem 8.2 and Lemma 8.4,
or \cite{Z2}, Lemmas II.2.1 and II.2.3).
An immediate consequence is that the support of any normal Radon measure on $\Omega$ is clopen.
(see \cite{D1}, Proposition 3, or \cite{B}, Theorem 8.6, or \cite{Z2}, Corollary II.2.2).
\smallskip

Following again J. Dixmier (see \cite{D1}, Definition 3), a {\it hyperstonian space} is defined as
a stonian space $\Omega$ such that the union of the supports of all normal Radon measures
on $\Omega$ is dense in $\Omega\;\!$. 

Taking into account the definition of hyperstonian spaces and using the above equivalences
$(1)\Leftrightarrow (2)\Leftrightarrow (3)\Leftrightarrow (4)$, it is easy to verify that,
for $\Omega$ a hyperstonian space and $E\subset\Omega\;\!$,
are equivalent:
\begin{itemize}
\item[(a)] $E\subset B$ where $B$ is a Borel subset of $\Omega$ such that $\mu (B)=0$ for \\
every normal Radon measure $\mu$ on $\Omega\;\!$;
\item[(b)] the closure $\overline{\! E}$ of $E$ has empty interior;
\item[(c)] $E$ is of first category
\end{itemize}
(see \cite{D1}, Proposition 5, or \cite{B}, Corollary 8.11, or \cite{Z2}, Corollary II.2.4).

In particular, if $\Omega$ is a hyperstonian space, then each subset of second category of $\Omega$
contains a dense open subset. Applying  Proposition \ref{Borel-fct}, we infer that, for any bounded Borel
function $f$ on $\Omega\;\!$, there exists a continuous function on $\Omega\;\!$,
equal to $f$ on some dense open subset of $\Omega\;\!$.

The counterpart of Corollary \ref{comm.AW} for hyperstonian spaces is
(see \cite{D1}, Theorem 2, or \cite{Z2}, Theorem II.2.5):

\begin{prop}\label{comm.W}
For a commutative $C^*$-algebra $Z$ are equivalent$\;\! :$
\begin{itemize}
\item[\rm (i)] $Z$ is $*$-isomorphic to a von Neumann algebra $($in other words, \\
$Z$ is a $W^*$-algebra$)$.
\item[\rm (ii)] The Gelfand spectrum $\Omega (Z)\!$ of $Z$ is a hyperstonian space.
\end{itemize}
\end{prop}

\section{Glimm ideals}

In this section we discuss a way to decompose an $AW^*$-algebra, along its centre, in a field of
$C^*$-algebras, which are in some respect simpler (for example,
they have trivial centre and simpler ideal structure), even if they are in general no longer $AW^*$-algebras.

Let $M$ be a non-zero $AW^*$-algebra, and $Z(M)$ its centre. Since $Z(M)$ is an $AW^*$-subalgebra of
$M$, according to Corollary \ref{comm.AW}, its Gelfand spectrum $\Omega$ is a stonian space.

The elements $t$ of $\Omega$ are characters (non-zero multiplicative linear functionals) on $Z$
and their kernels are maximal ideals of $Z$.
For every $t\in\Omega\;\!$, let $[t]$ denote the norm-closed two-sided  ideal of $M$, generated
by the kernel of $t$ (the "Glimm ideal" corresponding to $t$). Let further $M_t$ be the quotient
$C^*$-algebra $M/[t]\;\!$, and $x_t$ the canonical image of $x\in M$ in $M_t\;\!$.

The ideals $[t]$ were introduced by J. G. Glimm, who proved the following proposition for $M\!$
a $W^*$-algebra (\cite{G}, Remarks on page 232 and Lemma 10). However Glimm's proof works
also in the more general setting of $M\!$ an $AW^*$-algebra (an explicit proof can be found in
\cite{Z2}, Theorems II.3.6 and II.3.12).

\begin{prop}\label{Glimm}
Let $M$ be a non-zero $AW^*$-algebra, and $\Omega$ the Gelfand spectrum of its centre $Z(M)\;\!$.
Then we have for every $x\in M :$
\begin{align}
&\| x\| =\sup\limits_{t\in\Omega} \| x_t\|\;\! ,\qquad x\in M\;\! ; \label{sup} \\
&\text{the function }\Omega\ni t\longmapsto \| x_t\|\text{ is continuous.} \label{cont} 
\end{align}
\end{prop}

Using the notation of \cite{KW}, Definition 1.1, Proposition \ref{Glimm} establishes a decomposition
of the $AW^*$-algebra $M$ in the {\it continuous bundle of $C^*$-algebras}
$\big( \Omega\;\! , (M\ni x\longmapsto x_t\in M_t)_{t\in\Omega}\;\! ,M\big)$.
The usefulness of this decomposition depends on how particular the $C^*$-algebras $M_t$ are.

Already Glimm has proved that, in the case of a $W^*$-algebra $M$, the $C^*$-algebras $M_t$
are prime (\cite{G}, Lemma 11). His proof can be adapted to prove the following version of the
above result for $M$ an $AW^*$-algebra (see e.g. \cite{Z2}, Theorem III.2.12):

\begin{prop}\label{Glimm-factor}
Let $M$ be a non-zero $AW^*$-algebra, $\Omega$ the Gelfand spectrum of its centre $Z(M)\;\!$,
and $t\in\Omega\;\!$. Then
\begin{itemize}
\item[\rm (i)] the projections of $M_t=M/[t]$ are linearly ordered with respect to the Murray - von Neumann
preorder $\prec\, ;$
\item[\rm (ii)] the set of the closed two-sided ideals of the $C^*$-algebra $M_t$ are linearly ordered with
respect to inclusion $;$
\item[\rm (iii)] $M_t$ is a prime $C^*$-algebra.
\end{itemize}
\end{prop}

\begin{proof}
For (i) :

Since $M$ satisfies the Spectral Axiom (S), every projection in $M_t$ is of the form $e_t$
with $e\in M$ a projection (see e.g. \cite{S-Z}, Proposition 1/9.5).

Let $e\;\! ,f\in M$ be two arbitrary projections.
By the comparison theorem (see \cite{Ka1}, Lemma 3.3, or \cite{Berb2}, \S 14, Corollary 1 of Proposition 7,
or \cite{Z2}, Theorem III.1.11), there exists a central projection $p$ in $M$ such that
\begin{equation*}
ep\prec fp\;\! ,\quad e (1_M-p) \succ f (1_M-p)\;\! ,
\end{equation*}
hence
\begin{equation*}
e_tp_t\prec f_tp_t\;\! ,\quad e_t (1_M -p)_t \succ f_t (1_M -p)_t\;\! .
\end{equation*}
Since $t(p)$ is $1$ or $0\;\!$, and $t(1_M)=1\;\!$, either 
\begin{equation*}
t(1_M -p) =1-t(p) =1-1=0\Longrightarrow 1_M -p\in [t]\Longrightarrow (1_M -p)_t=0\;\! ,
\end{equation*}
or
\begin{equation*}
t(p)=0\Longrightarrow p\in [t]\Longrightarrow p_t=0\;\! .
\end{equation*}
In the first case we have $e_t\prec f_t\;\!$, and in the second case, $e_t\succ f_t\;\!$.
\smallskip

For (ii) :

Let $I ,J$ be any two closed two-sided ideals in $M_t\;\!$. Since the closed two-sided
ideal $\{ x\in M ; x_t\in I\}$ of the $AW^*$-algebra $M$ is the closed linear span
of the projections contained in it (see e.g. \cite{Z2}, Lemma III.2.3, or
\cite{S-Z}, 9.3.(3) and Proposition 9.4.1), $I$ is the closed linear span of the projections
belonging to it. Similarly, $J$ is the closed linear span of the projections in $J$.

Let us now assume that $J$ is not contained in $I$. According to the above discussion,
there exists a projection $e\in M$ such that $e_t\in J$ but $e_t\notin I$, and, to show
that then $I\subset J$, we have to verify that, for every projection $f\in M$,
$f_t\in I\Longrightarrow f\in J$.

For let $f\in M$ be a projection with $f_t\in I$. By the above proved (i), either
$e_t\prec f_t\;\!$, or $e_t\succ f_t\;\!$.

$e_t\prec f_t$ is not possible, because
if for some $v\in M_t$ we have $v^*v=e_t$ and $v\;\! v^*\leq f_t\;\!$, then
$v^*v=e_t=v^*v\;\! v^*v\leq v^*f_t v$ implies successively
$0\leq \big( (1_{M_t}-f_t)\;\! v\big)^{\! *} (1_{M_t}-f_t)\;\! v =v^*v-v^* f_t\;\! v\leq 0\;\!$,
$(1_{M_t}-f_t)\;\! v =0\;\!$, $v=f_t\;\! v$, $e_t=v^*v=v^*f_t\;\! v\in v^*I v\subset I$,
in contradiction with the assumption $e_t\notin I$.

Consequently $e_t\succ f_t\;\!$, hence we have, for some $w\in M_t\;\!$, $w^*w=f_t$ and
$w\;\! w^*\leq e_t\;\!$. Then $w^*w=f_t=w^*w\;\! w^*w\leq w^*e_t w$ and we deduce, by a
similar reasoning as before, that $f_t =w^* e_t\;\! w\in w^*J w\subset J$.
\smallskip

For (iii) :

Let $I ,J$ be closed two-sided ideals of $M_t$ such that $I J=\! \{ 0\}$. By (ii),
either $I\subset J$ or $J\subset I$. In the first case $I=I^2\subset I J=\{ 0\}\;\!$,
and in the second case, $J=J^2\subset I J=\{ 0\}\;\!$.

\end{proof}

We recall that a $C^*$-algebra $A$ is called {\it primitive} if there is a
faithful irreducible $*$-representation of $A$.

As it is well known, if $A$ is primitive then it is prime. For let $I ,J$ be closed two-sided
ideals of $A$ such that $I J=\! \{ 0\}\;\!$,
and choose some faithful irreducible $*$-representation $\pi : A\longrightarrow B(H)\;\!$.
Assuming that $J\neq \{ 0\}\;\!$, there exists some $0\neq x\in J$. Now $\pi (x)\neq 0$ yields
$\pi (x)\;\!\xi\neq 0$ for some $\xi\in H$, so $\pi (J)\;\!\xi$ is a non-zero linear subspace
of $H$, invariant for $\pi (A)\;\!$. Since, according to Kadison's transitivity theorem (see
\cite{K1}, Theorem 1 or most textbooks on $C^*$-algebras) $\pi (A)$ acts
algebraically irreducibly upon $H$, we have $\pi (J)\;\!\xi =H$. Thus
$\pi (I) H=\pi (I J)\;\!\xi =\{ 0\}$ and by the faithfulness of $\pi $ we conclude that $I=\{ 0\}\;\!$.

J. Dixmier has proved also the inverse implication in the case of a
separable $C^*\!$-algebra $A\;\!$: $A$ prime $\Longrightarrow\! A$ primitive
(see \cite{D2}, Corollary 1 of Theorem 2 or \cite{P}, Proposition 4.3.6).
However, as Nik Weaver has pointed out (see \cite{W}), there exist (necessarily non-separable)
prime $C^*$-algebras which are not primitive (see also \cite{AT}, Section 4).
This makes remarkable the following result :

\begin{thm}\label{halpern}
Let $M$ be a non-zero $AW^*$-algebra, $\Omega$ the Gelfand spectrum of its centre $Z(M)\;\!$,
and $t\in\Omega\;\!$. Then $M_t=M/[t]$ is a primitive $C^*$-algebra.
\end{thm}

Theorem \ref{halpern} was proved by H. Halpern in the case of $M$ a $W^*$-algebra
(\cite{H}, Theorem 4.6, see also \cite{Z2}, Theorem III.3.18).
Later on K. Saito succeeded to adapt Halpern's proof to the case of general $AW^*$-algebras
(\cite{Sa2}, Theorem 3.10). In the remaining part of this section we will sketch the proof of
Theorem \ref{halpern}.
\smallskip

Let $Z$ be a unital commutative $C^*$-algebra, and $X$ a $Z$-modul.
A subset $K\subset X$ is called {\it $Z$-convex} if, for every $x_1\;\! ,x_2\in K$ and $z\in Z,$
$0\leq z\leq 1_{\! Z}\;\!$, we have $z\;\! x_1 + (1_{\! Z} -z)\;\! x_2\in K$.
For $K\subset X$ $Z$-convex, an element $x\in K$ is called {\it $Z$-extremal} if,
for $x_1\;\! ,x_2\in K$ and $z\in Z$, $0\leq z\leq 1_{\! Z}\;\!$, $z$ and $1_{\! Z}-z$ invertibles,
such that $x=z\;\! x_1 + (1_{\! Z} -z)\;\! x_2\;\!$, we must have $x_1=x_2=x\;\!$.
It turns out that, for $Z$-convex $K\subset X$ and $x\in K$, $Z$-extremality and usual
extremality are equivalent (\cite{Z2}, Theorem II.5.2, see also \cite{S-Z}, Proposition 9.27
and \cite{Sa2}, Lemma 1.5) :

\begin{prop}\label{Z-extr}
Let $Z$ be a unital commutative $C^*$-algebra, $X$ a $Z$-modul, $K\subset X$ a
$Z$-convex set, and $x\in X$. Then are equivalent $:$
\begin{itemize}
\item[\rm (i)] $x$ is a $Z$-extreme point of $K$.
\item[\rm (ii)] If $x_1\;\! ,x_2\in K\!$ and $\displaystyle x=\frac 12 x_1+\frac 12 x_2\;\!$, then
$x_1=x_2=x\;\!$.
\end{itemize}
\end{prop}

\begin{proof}
Implication (i)$\Longrightarrow$(ii) is clear.

Now let us assume (ii) and let $x_1\;\! ,x_2\in K$, $z\in Z$, $0\leq z\leq 1_{\! Z}\;\!$, $z$ and
$1_{\! Z}-z$ invertibles, be such that $x=z\;\! x_1 + (1_{\! Z} -z)\;\! x_2\;\!$.

By the invertibility of $z$ and $1_{\! Z}-z\;\!$, there exist scalars $0<\alpha<\beta <1$ such that
$\alpha\;\! 1_{\! Z}\leq z\leq \beta\;\! 1_{\! Z}\;\!$.
Let $z_1\;\! ,z_2\in Z$ be the positive respectively the negative part of the
self-adjoint element $2\;\! z-1_{\! Z}\in Z\;\!$:
\begin{equation*}
2\;\! z-1_{\! Z} =z_1 -z_2\text{ with }z_1\;\! ,z_2\geq 0\text{ and }z_1\;\! z_2 =0\;\! .
\end{equation*}
Then $z_1+z_2=| 2\;\! z-1_{\! Z} |\leq \max \{ |2\;\! \alpha -1|\;\! ,|2\;\! \beta -1|\} <1\;\!$,
hence \\ $0\leq z_1\;\! ,z_2\leq 1_{\! Z}$ and $1_{\! Z} -z_1-z_2$ is invertibil.
Since $K$ is $z$-convex, the elements
\begin{equation*}
y_1:=z_1\;\! x_1 +(1_{\! Z} -z_1)\;\! x_2\;\! ,\quad y_2:=(1_{\! Z} -z_2)\;\! x_1 +z_2\;\! x_2
\end{equation*}
belong to $K$. Since $\displaystyle x=\frac 12\;\! y_1 +\frac 12\;\! y_2\;\!$, by (ii) we obtain
\smallskip

\centerline{$y_1=y_2\Longleftrightarrow (1_{\! Z} -z_1-z_2)\;\! x_1 =(1_{\! Z} -z_1-z_2)\;\! x_2\;\! .$}
\medskip

\noindent Using the invertibility of $1_{\! Z} -z_1-z_2\;\!$, we conclude that $x_1=x_2\;\!$.

\end{proof}

For $M$ a unital $C^*$-algebra and $Z$ its centre, we will call {\it $Z$-state of $M$} each
$Z$-module map $\Phi : M\longrightarrow Z$ satisfying the equivalent conditions
\medskip

\centerline{$\Phi \geq 0\text{ and }\Phi (1_M)=1_M \Longleftrightarrow
\|\Phi \|\leq 1\text{ and }\Phi (1_M)=1_M$}
\medskip

\noindent (cf. \cite{Z2}, Lemma II.5.5). The set $S_Z(M)$ of all $Z$-states of $M$ is clearly $Z$-convex.
A $Z$-state will be called {\it extremal} (resp. {\it $Z$-extremal}) if it is an extreme point (resp.
$Z$-extreme point) of $S_Z(M)\;\!$.

A first step in the proof of Theorem \ref{halpern} is the following

\begin{prop}\label{exist}
Let $M$ be a non-zero $AW^*$-algebra, $Z$ its centre, and $\Omega$ the Gelfand spectrum of $Z$.
For each projection $e\in M$ with central support $1_M$ there exists a $Z$-extremal $Z$-state $\Phi$
of $M$ such that $\Phi (e)=1_M\;\!$.
\end{prop}

Proposition \ref{exist} was proved in \cite{H} in the case of a $W^*$-algebra $M$
(\cite{H}, Proposition 4.1). In the proof a Krein-Milman type theorem for compact $Z$-convex sets
and $Z$-extreme points (\cite{H}, Theorem 2.2) is used.
This is avoided in \cite{Z2} (in the proof of \cite{Z2}, Theorem III.3.18) by using the usual
Krein-Milman theorem and the above Proposition \ref{Z-extr} (alias \cite{Z2}, Theorem II.5.2).

In the case of a general $AW^*$-algebra $M$, Proposition \ref{exist} was proved
in \cite{Sa2} (\cite{Sa2}, Corollary 1.7). In the proof  Krein-Milman type theorems
can not be used because of lack of compactness. Instead, a Hahn-Banach type theorem,
due to G. Vincent-Smith (\cite{V-S}, Theorem 1 and the Addendum to it on page 76), is used.
The proof goes so:

Let us consider the $C^*$-subalgebra
\medskip

\centerline{$M_0:=\{ z_1\;\! e+z_2\;\! (1_{\! M}-e) ; z_1\;\! ,z_2\in Z\}\supset Z$}
\medskip

\noindent of $M$, and the $Z$-module map
\medskip

\centerline{$\Phi_0 : M_0\ni z_1\;\! e+z_2\;\! (1_{\! M}-e)\longmapsto z_1\in Z.$}
\medskip

\noindent It is easily seen that $\Phi_0$ is a $Z$-state of $M_0\;\!$, and actually an extreme point
of $S(M_0)\;\!$.
Using the Hahn-Banach type theorem of G. Vincent-Smith (together with Addendum), one deduces
the existence of an extension of $\Phi_0$ to a $Z$-state $\Phi$ of $M\;\!$, which is an extreme point of
the set $S(M)$ of all $Z$-states of $M$. According to Proposition \ref{Z-extr}, $\Phi$ is even $Z$-extremal.
We have also $\Phi (e)=\Phi_0(e)=1_{\! M}\;\!$.
\smallskip

Let $M$ be a non-zero $AW^*$-algebra, $Z$ its centre, and $\Phi$ a $Z$-state of $M$. 
Following H. Widom (\cite{Wid}, Section II.3), it is possible to associate to $\Phi$ an
$AW^*$-module $X_{\Phi }$ over $Z$ (notion defined in \cite{Ka3}, Section 3) and a
$Z$-linear $*$-homomorphism $\pi_{\Phi}$ from $M$ into the type I $AW^*$-algebra
$B_Z(X_{\Phi })$ of all bounded $Z$-module maps $X_{\Phi} \longrightarrow X_{\Phi}\;\!$,
similarly as the GNS-representation is associated to a state of a $C^*$-algebra.
Briefly :

Let $I_{\Phi}$ denote the left ideal $\{ x\in M ; \Phi (x^*x)=0\}$ of $M\;\!$, and $x_{\Phi}$ the
canonical image of $x\in M$ in the quotient space $M/I_{\Phi}\;\!$.
A $Z$-valued inner product can be defined on $M/I_{\Phi}$ by setting
$(x_{\Phi} | y_{\Phi})_{\Phi} :=\Phi (y^*x)\;\!$.
Now $X_{\Phi}$ is the $AW^*$-module completion of the $Z$-valued inner product space
$M/I_{\Phi}\;\!$, as defined in \cite{Wid}, Section II.3. $M/I_{\Phi}$ will be  dense linear subspace
of $X_{\Phi}$ and $\pi_{\Phi}(a)$ is defined by $\pi_{\Phi}(a) x_{\Phi}=(ax)_{\Phi}\;\!$.
$(1_M)_{\Phi}$ is a kind of cyclic vector for $\pi_{\Phi}$ in the sense that the $AW^*$-submodule
of $X_{\Phi}\;\!$, generated by $\pi_{\Phi}(M) (1_M)_{\Phi}=M/I_{\Phi}\;\!$, is $X_{\Phi}$ itself.
$\Phi$ is reobtained from $\pi_{\Phi}$ similarly as in the case of GNS-representations :
\begin{equation}\label{GNSW}
\Phi (a)=\big( \pi_{\Phi}(a) (1_M)_{\Phi} \big| (1_M)_{\Phi} \big)_{\! \Phi}\;\! ,\qquad a\in M .
\end{equation}

Let us call (following \cite{Sa2}) $\pi_{\Phi}$ the GNSW-{\it representation} of $M$ associated
to $\Phi\;\!$.

The next step in the proof of Theorem \ref{halpern} is the following

\begin{prop}\label{GNS}
Let $M$ be a non-zero $AW^*$-algebra, $Z$ its centre, and $\Omega$ the Gelfand spectrum of $Z$.
For $\Phi$ a $Z$-state of $M$ and $\pi_{\Phi} : M\longrightarrow B_Z(X_{\Phi})$ the associated
{\rm GNSW}-representation, the following statements are equivalent $:$
\begin{itemize}
\item[\rm (i)] $\Phi$ is $Z$-extremal.
\item[\rm (ii)] The commutant of $\pi_{\Phi}(M)$ in $B_Z(X_{\Phi})$ is $\pi_{\Phi}(Z)\;\!$.
\item[\rm (iii)] For each $t\in \Omega\;\!$, the state $\Phi_t : M\ni a\longmapsto t\big( \Phi (a)\big)$
is pure.
\end{itemize}
Moreover, if the the above equivalent conditions are satisfied, then, for each $t\in \Omega\;\!$,
the kernel of the irreducible {\rm GNS}-representation associated to $\Phi_t$ is the closure of
$[t]+{\rm Ker}(\pi_{\Phi})\;\!$.
\end{prop}

In the case of a $W^*$-algebra $M$, Proposition \ref{GNS} is covered by \cite{H}, Theorem 4.3, 
its Corollary and the reasoning in the proof of Theorem 4.6 concerning the kernel of $\Psi\circ\pi\;\!$.
In \cite{Z2} it corresponds to Theorem II.5.16.

In the case of an arbitrary $AW^*$-algebra $M$, Proposition \ref{GNS} corresponds to
\cite{Sa2}, Lemma 2.3 and the reasoning in the proof of Theorem 3.10 concerning the
kernel of $L\circ \pi_{\zeta}\circ \pi_{\Phi}\;\!$.
\smallskip

The final step in the proof of Theorem \ref{halpern} is

\begin{prop}\label{proj}
Let $M$ be a non-zero $AW^*$-algebra, and $Z$ its centre. Then there exists a projection
$e\in M$ of central support $z(e)=1_M$ such that, 
\begin{equation}\label{feldman}
\begin{array}{l}
\text{for each projection }0\neq f\in M ,\text{there are} \\
\text{a projection }0\neq p\in Z\;\!\text{and finitely many} \\
\text{mutually orthogonal projections }e_0\;\! , \cdots ,e_{n(f)}\in M \\
\text{satisfying }e\;\! p=\sum\limits_{j=0}^{n(f)} e_j\text{ and }e_j\prec f\;\! ,0\leq j\leq n(f)\;\! .
\end{array}
\end{equation}
If $e$ is as above and $\Phi$ is a $Z$-state of $M$ such that $\Phi (e)=1_M$, then the
associated {\rm GNSW}-representation $\pi_{\Phi}$ is faithful.
\end{prop}

\begin{proof}
For $M$ semi-finite, we can choose for $e$ any finite projection of central support $z(e)=1_M\;\!$.
The proof is a reproduction of the proof of \cite{Z2}, Lemma III.3.15 :

Let $\mathcal{F}$ be a maximal family of mutually orthogonal and equivalent projections, each one
$\leq e$ and equivalent to $f$. Since the projection $e$ is finite, $\mathcal{F}$ consists of finitely many
elements $f_1\;\! , \cdots ,f_{n(f)}\;\!$. Let $f_0$ denote $e-\sum\limits_{j=1}^{n(f)} f_j\;\!$.
By the comparison theorem there is a projection $p\in Z$ such that

\centerline{$f_0\;\! p\prec f\;\! p\;\! ,\quad f_0\;\! (1_M-p)\succ f\;\! (1_M-p)\;\! .$}
\medskip

\noindent Then $p\neq 0\;\!$, because otherwise we would have $f_0\succ f$, in contradiction
with the maximality of $\mathcal{F}\;\!$. Setting $e_j:= f_0\;\! p\;\!$, the proof is done.
\smallskip

If $M$ is purely infinite, we use a result of J. Feldman (\cite{F}, Theorem 1) : there exists a
projection $e\in M$ of central support $z(e)=1_M$ such that, for any projection $g\in M$ of
central support $1_M\;\!$, we have $e\prec g$.
Then, for any projection $0\neq f\in M$, $f+\big( 1_M-z(f)\big)$ is a projection of central
support $1_M\;\!$, hence $e\prec f+\big( 1_M-z(f)\big)$. Setting $p:=z(f)\;\!$, $p$ is a non-zero
projection in $Z$ and we have
\smallskip

\centerline{$e\;\! p\prec \Big( f+\big( 1_M-z(f)\big)\! \Big) p =f\;\! p=f\;\! .$}

Now let $\Phi$ be a $Z$-state of $M$ such that $\Phi (e)=1_M\;\!$.
Assume that $\pi_{\Phi}$ is not faithful. Then there exists a non-zero projection $f$ in the
kernel of $\pi_{\Phi}\;\!$. Let $p$ and $e_0\;\! , \cdots ,e_{n(f)}$ be as in (\ref{feldman}).
For every $0\leq j\leq n(f)\;\!$, $e_j\prec f$ belongs to the kernel of $\pi_{\Phi}\;\!$.
Consequently also $e\;\! p=\sum\limits_{j=0}^{n(f)} e_j$ is in the kernel of $\pi_{\Phi}$
and, using (\ref{GNSW}), we deduce
\begin{equation*}
p =1_M\;\! p =\Phi (e)\;\! p=\Phi (e\;\! p)=
\big( \pi_{\Phi}(e\;\! p) (1_M)_{\Phi} \big| (1_M)_{\Phi} \big)_{\! \Phi} =0\;\! ,
\end{equation*}
in contradiction with $p\neq 0\;\!$.

\end{proof}

In the case of a $W^*$-algebra $M$, Proposition \ref{proj} corresponds to \cite{H}, Proposition 4.5.
In \cite{Z2} it is consequence of Lemma III.3.15, Lemma III.3.16 and Corollary III.3.13.

In the case of a general $AW^*$-algebra $M$, Proposition \ref{proj} corresponds to
\cite{Sa2}, Lemma 2.2.
\smallskip

Now we can present the
\smallskip

{\it Proof of Theorem \ref{halpern}.}
Let $M$ be a non-zero $AW^*$-algebra, and $\Omega$ the Gelfand spectrum of its centre $Z\;\!$.
\begin{itemize}
\item Choose a projection $e\in M$ as in Proposition \ref{proj}.
\item By Proposition \ref{exist}, there exists a $Z$-extremal $Z$-state $\Phi$ of $M$ such that
$\Phi (e)=1_M\;\!$.
\item According to Proposition \ref{GNS}, for every $t\in \Omega\;\!$, the state
\smallskip

\centerline{$\Phi_t : M\ni a\longmapsto t\big( \Phi (a)\big)$}
\smallskip

\noindent is pure and the kernel of the irreducible GNS-representation $\pi_{\Phi_t}\;\!$,
associated to $\Phi_t\;\!$, is the closure of $[t]+{\rm Ker}(\pi_{\Phi})\;\!$,
where $\pi_{\Phi}$ denotes the GNSW-representation associated to $\Phi\;\!$.
\item Applying Proposition \ref{proj}, we obtain ${\rm Ker}(\pi_{\Phi})=\{ 0\}$ and
thus ${\rm Ker}(\pi_{\Phi_t})=[t]$ for every $t\in\Omega\;\!$.
\end{itemize}

We conclude that, for every $t\in\Omega\;\!$, the Glimm ideal $[t]$ is the kernel
of the irreducible $*$-representation $\pi_{\Phi_t}\;\!$, hence it is a primitive ideal.
In other words, all quotient $C^*$-algebras $M_t=M/[t]$ are primitive.

\noindent\hspace{12.3 cm}$\square$

\section{The norm of inner generalized derivations in prime $C^*$-algebras}
 
As was reported at the end of Section 1, J. G. Stampfli has proved the
following formula for the norm of an inner generalized derivation
$\delta_{a,b} : B(H)\ni x\longmapsto ax-xb\in B(H)$ with $a\;\! ,b\in B(H)\;\!$,
$H$ a (non-zero, complex) Hilbert space
(see \cite{St}, Theorem 8) :
\begin{equation}\label{St1}
\| \delta_{a,b}\| =\min\limits_{\lambda\in\mathbb{C}} ( \| a-\lambda 1_H\| +\| b-\lambda 1_H\| )\;\! .
\end{equation}
He noticed that, using Kadison's transitivity theorem, formula (\ref{St1}) can be proved
for inner generalized derivations of arbitrary primitive $C^*$-algebras (see \cite{St}, Corollary 2
of Theorem 8) :

\begin{prop}\label{primit}
Let $A\neq \{ 0\}$ be a primitive unital $C^*$-algebra, and $a\;\! ,b\in A$. Then the norm of the
inner generalized derivation
\smallskip

\centerline{$\delta_{a,b}\! :\! A\ni x\longmapsto ax-xb\in A$}
\smallskip

\noindent is given by the formula
\begin{equation}\label{St2}
\| \delta_{a,b}\| =\min\limits_{\lambda\in\mathbb{C}} ( \| a-\lambda 1_{\! A}\| +\| b-\lambda 1_{\! A}\| )\;\! .
\end{equation}
\end{prop}

H. Halpern realized that formula (\ref{St2}) holds true also for $C^*$-algebras $A$ whose
closed two-sided ideals are linearly ordered by inclusion (see \cite{H2} or the comments in the
proof of \cite{E}, Corollary 4.8). This kind of $C^*$-algebras are necessarily prime (cf. the proof of
(iii) in Proposition \ref{Glimm-factor}).

Our goal in this section is to prove formula (\ref{St2}) for any prime $C^*$-algebra $A$.
The proof will consist in a reduction to Proposition \ref{primit}.
The tool to do this is \cite{EZ}, Proposition 3.1 :

\begin{prop}\label{sep}
Let $A$ be a prime $C^*$-algebra, and $B_0$ a separable $C^*$-subalgebra of $A\;\!$.
Then there exists a separable primitive $C^*$-subalgebra $B$ of $A\!$ containing $B_0\;\!$.
\end{prop}

\begin{proof}
By \cite{EZ}, Proposition 3.1, there exists a separable prime $C^*$-subalgebra
$B$ of $A$ containing $B_0\;\!$. Since $B$ is separable, by Dixmier's theorem
(see \cite{D2}, Corollary 1 of Theorem 2 or \cite{P}, Proposition 4.3.6) $B$ is
primitive.

\end{proof}

Now our result is

\begin{thm}\label{prime}
Let $A\neq \{ 0\}$ be a prime unital $C^*$-algebra, and $a\;\! ,b\in A$. Then the norm of the
inner generalized derivation
\smallskip

\centerline{$\delta_{a,b}\! :\! A\ni x\longmapsto ax-xb\in A$}
\smallskip

\noindent is given by the formula
\begin{equation}
\| \delta_{a,b}\| =\min\limits_{\lambda\in\mathbb{C}} ( \| a-\lambda 1_{\! A}\| +\| b-\lambda 1_{\! A}\| )\;\! .
\tag{\ref{St2}}
\end{equation}
\end{thm}

\begin{proof}
For each integer $n\geq 1\;\!$, let $x_n\in A\;\! ,\| x_n\|\leq 1\;\!$, be such that
\begin{equation}\label{n}
\| \delta_{a,b}(x_n)\| \geq \| \delta_{a,b}\| -\frac 1n\;\! ,\qquad n\geq 1\;\! .
\end{equation}
The $C^*$-subalgebra $B_0$ of $A\;\!$, generated by
$\{ a\;\! ,b\;\! ,1_A\}\cup \{ x_n ; n\geq 1\}\;\!$, is separable.
By Proposition \ref{sep}, there exists a primitive $C^*$-subalgebra $B$ of $A$ containing $B_0\;\!$.

Since $a\;\! ,b\in B\;\!$, $\delta_{a,b}$ leaves $B$ invariant. To the restriction
$\delta_{a,b} \lceil_{B}$ we can apply Proposition \ref{primit}, obtaining
\begin{equation}\label{B}
\| \delta_{a,b} \lceil_{B}\| =\min\limits_{\lambda\in\mathbb{C}} ( \| a-\lambda 1_{\! A}\| +\| b-\lambda 1_{\! A}\| )\;\! .
\end{equation}

Now, since every $x_n$ belongs to $B\;\!$, we have for every $n\geq 1$
\begin{equation*}
\| \delta_{a,b}\| \geq \| \delta_{a,b} \lceil_{B}\| \geq
\| \delta_{a,b}(x_n)\| \overset{\rm (\ref{n})}{\geq} \| \delta_{a,b}\| -\frac 1n\;\! .
\end{equation*}
Consequently $\| \delta_{a,b}\| =\| \delta_{a,b} \lceil_{B}\|$ and, using (\ref{B}), we
obtain (\ref{St2}).

\end{proof}

\section{The norm of inner generalized derivations in $AW^*$-algebras}

In this last section we will prove formulas, related to formula (\ref{formula}), for the norm
of inner generalized derivations of arbitrary $AW^*$-algebras $M$ (Theorem \ref{main}
and Corollary \ref{loc}), characterize the situation when formula (\ref{formula}) holds true
(Proposition \ref{char}), and illustrate by examples which situations can actually happen
(Examples \ref{ex1} and \ref{ex2}).

We can compute the norm of an inner generalized derivations of an $AW^*$-algebra
\begin{itemize}
\item either using the decomposition of $M$ in the continuous bundle $(M_t)_{t\in\Omega}$
of prime $C^*$-algebras (possible by Proposition \ref{Glimm-factor}) and applying
Theorem \ref{prime} in each fibre $M_t\;\!$,
\item or using the decomposition of $M$ in the continuous bundle $(M_t)_{t\in\Omega}$
of primitive $C^*$-algebras (possible by Theorem \ref{halpern}) and applying
Proposition \ref{primit} in each fibre $M_t\;\!$.
\end{itemize}
The computations are the same in both variants.
In the first variant Theorem \ref{prime} is the onerous component : its proof uses Proposition \ref{sep}
(alias \cite{EZ}, Proposition 3.1), whose proof is rather cumbersome.
In the second variant Theorem \ref{halpern} has a laborious proof.

\begin{lem}\label{isc}
Let $M$ be a non-zero $AW^*$-algebra, $Z$ its centre, $\Omega$ the Gelfand spectrum of $Z$,
and $a\;\! ,b\in M$. Then
\begin{itemize}
\item[\rm (i)] The function
\begin{equation*}
\Omega\ni t\longmapsto \| \delta_{a_t ,b_t}\| =\sup\limits_{x\in M,\;\! \| x\| <1} \| \delta_{a, b}(x)_t\|
\end{equation*}
is lower semicontinuous.
\item[\rm (ii)] $\|  \delta_{a, b}\| =\sup\limits_{t\in \Omega} \| \delta_{a_t ,b_t}\|\;\! .$
\end{itemize}
\end{lem}

\begin{proof}
For (i) :

For $t\in \Omega$ and $x\in M ,\| x\| <1\;\!$, we have
\begin{equation*}
\| \delta_{a, b}(x)_t\| =\| (ax-xb)_t\| =\| \delta_{a_t ,b_t} (x_t)\|\leq \| \delta_{a_t ,b_t}\|\! \cdot\! \| x_t\|
\leq \| \delta_{a_t ,b_t}\|\;\! ,
\end{equation*}
so
\begin{equation}\label{less}
\sup\limits_{x\in M,\;\! \| x\| <1} \| \delta_{a, b}(x)_t\| \leq \| \delta_{a_t ,b_t}\|\;\! ,\qquad t\in \Omega\;\! .
\end{equation}

Now let $t\in \Omega$ be arbitrary.
For every $\varepsilon >0$ there is some $y_t\in M_t\;\!$,
$\| y_t\| <1\;\!$,  such that $\|\delta_{a_t ,b_t}(y_t)\| >\| \delta_{a_t ,b_t}\| -\varepsilon\;\!$.
Since the quotient norm $\| y_t\|$ is equal to $\inf\limits_{x\in M ,\;\! x_t=y_t} \| x\|\;\!$,
we have $\| x\| <1$ for some $x\in M$ with $x_t=y_t\;\!$. Thus there exists $x\in M$
with $\| x\| <1$ such that
\begin{equation*}
\| \delta_{a, b}(x)_t\| =\|\delta_{a_t ,b_t}(x_t)\| >\| \delta_{a_t ,b_t}\| -\varepsilon\;\! .
\end{equation*}
Therefore
\begin{equation}\label{epsilon}
\sup\limits_{x\in M,\;\! \| x\| <1} \| \delta_{a, b}(x)_t\| > \| \delta_{a_t ,b_t}\| -\varepsilon\;\! .
\end{equation}

Since $\varepsilon >0$ is in (\ref{epsilon}) arbitrary, we conclude that
\begin{equation}\label{greater}
\sup\limits_{x\in M,\;\! \| x\| <1} \| \delta_{a, b}(x)_t\| \geq \| \delta_{a_t ,b_t}\|\;\! ,\qquad t\in \Omega\;\! .
\end{equation}

(\ref{less}) and (\ref{greater}) yield the desired equality
\begin{equation*}
\sup\limits_{x\in M,\;\! \| x\| <1} \| \delta_{a, b}(x)_t\| = \| \delta_{a_t ,b_t}\|\;\! ,\qquad t\in \Omega\;\! .
\end{equation*}
The lower semicontinuity of $\Omega\ni t\longmapsto \| \delta_{a_t ,b_t}\|$ follows because
it is the lowest upper bound of the functions
\begin{equation*}
\Omega\ni t\longmapsto \| \delta_{a, b}(x)_t\|\;\! ,\qquad x\in M ,\| x\| <1\;\! ,
\end{equation*}
which are continuous according to (\ref{cont}) in Proposition \ref{Glimm}.
\smallskip

For (ii) :

Using (\ref{sup}) in Proposition \ref{Glimm}, we obtain for every $x\in M$
\begin{equation*}
\begin{split}
\| \delta_{a ,b}(x)\| =\;&\sup\limits_{t\in \Omega} \| \delta_{a ,b}(x)_t\|
=\sup\limits_{t\in \Omega} \| \delta_{a_t ,b_t}(x_t)\|\leq \sup\limits_{t\in \Omega}
\| \delta_{a_t ,b_t}\|\! \cdot\! \| x_t\| \\
\leq\;& \sup\limits_{t\in \Omega} \| \delta_{a_t ,b_t}\|\! \cdot\! \| x\|\;\! ,
\end{split}
\end{equation*}
so
\begin{equation*}
\| \delta_{a ,b}\|\leq \sup\limits_{t\in \Omega} \| \delta_{a_t ,b_t}\|\;\! .
\end{equation*}
The inverse inequality is consequence of the following computation, in which $t\in \Omega$
is arbitrary :
\begin{equation*}
\begin{split}
\| \delta_{a_t ,b_t}\| =\;&\!\!\! \sup\limits_{y\in M ,\;\! \| y_t\| <1}\!\! \| \delta_{a_t ,b_t}(y_t)\|
=\!\!\! \sup\limits_{x\in M ,\;\! \| x\| <1}\!\! \| \delta_{a_t ,b_t}(x_t)\|
=\!\!\! \sup\limits_{x\in M ,\;\! \| x\| <1}\!\! \| \delta_{a ,b}(x)_t\| \\
\leq\;&\!\!\! \sup\limits_{x\in M ,\;\! \| x\| <1}\!\! \| \delta_{a ,b}(x)\| =\| \delta_{a ,b}\|\;\! .
\end{split}
\end{equation*}

\end{proof}

\begin{lem}\label{comp}
Let $M$ be a non-zero $AW^*$-algebra, $Z$ its centre, $\Omega$ the Gelfand spectrum of $Z$,
and $a\;\! ,b\in M$. Then
\begin{itemize}
\item[\rm (i)] There exists a unique continuous complex function $f$ on $\Omega$ such that
$\{ t\in \Omega ; f(t)\neq \| \delta_{a_t ,b_t}\| \}$ is a set of first category.
\item[\rm (ii)] $0\leq f(t)\leq \| a\| +\| b\|$ for all $t\in \Omega\;\!$.
\item[\rm (iii)] $X_{a ,b}:=\big\{ (t ,\lambda ) ; t\in \Omega\;\! ,\lambda\in\mathbb{C}\;\! ,
f(t) =\| a_t -\lambda 1_{M_t}\| +\| b_t -\lambda 1_{M_t}\| \big\}$
is a closed, hence compact subset of the product topological space
$\Omega\times \{ \lambda\in\mathbb{C} ; |\lambda |\leq \| a\| +\| b\| \}\;\!$.
\item[\rm (iv)] The projection map $X_{a ,b}\ni (t ,\lambda )\longmapsto t\in \Omega$
is surjective.
\end{itemize}
\end{lem}

\begin{proof}
For (i) :

By Lemma \ref{isc}, the function $\Omega\ni t\longmapsto \| \delta_{a_t ,b_t}\|$ is bounded and
lower semicontinuous, hence Borel. According to Proposition \ref{Borel-fct}, it is equal to a
continuous function $f : \Omega\longrightarrow \mathbb{C}$ on a subset of second category
of $\Omega\;\!$. The uniqueness of $f$ is consequence of the density of the second category
subsets of $\Omega$ (the Baire category theorem, see e.g. \cite{Eng}, Theorem 3.9.3).
\smallskip

For (ii) :

Let $S$ be the second category subset $\{ t\in \Omega ; f(t)= \| \delta_{a_t ,b_t}\| \}$ of $\Omega\;\!$.
Since $S$ is dense in $\Omega$ and $0\leq f(t)=\| \delta_{a_t ,b_t}\| \leq \| a_t\| +\| b_t\| \leq \| a\| +\| b\|$
for all $t\in S$, and $f$ is continuous, we have $0\leq f(t)\leq \| a\| +\| b\|$ for all $t\in \Omega\;\!$.
\smallskip

For (iii) :

First of all, $X_{a ,b}$ is a closed subset of $\Omega\times \mathbb{C}\;\!$.
For let $\big( (t_{\iota} ,\lambda_{\iota} )\big)_{\iota}$ be a net in $X_{a ,b}\;\!$,
convergent to $(t ,\lambda )\in \Omega\times \mathbb{C}\;\!$.
By the continuity of $f$,
\begin{equation*}
\lim\limits_{\iota} f(t_{\iota})=f(t)\;\! .
\end{equation*}
On the other hand, we have also
\begin{equation*}
\begin{split}
&\lim\limits_{\iota} \big( \| a_{t_{\iota}} -\lambda_{\iota} 1_{M_{t_{\iota}}}\| +
\| b_{t_{\iota}} -\lambda_{t_{\iota}} 1_{M_{t_{\iota}}}\| \big) \\
=\;&\lim\limits_{\iota} \big( \| (a -\lambda_{\iota} 1_M)_{t_{\iota}}\| +
\| (b -\lambda_{t_{\iota}} 1_M)_{t_{\iota}}\| \big) \\
=\;& \| (a -\lambda 1_M)_{t}\| +\| (b -\lambda 1_M)_{t}\| \\
=\;&\| a_t -\lambda 1_{M_t}\| +\| b_t -\lambda 1_{M_t}\|\;\! .
\end{split}
\end{equation*}
Indeed, for $x=a\text{ or }b\;\!$, since
\begin{equation*}
\begin{split}
&\big|\;\! \| (x -\lambda_{\iota} 1_M)_{t_{\iota}}\| - \| (x -\lambda 1_M)_{t}\|\;\! \big| \\
\leq\;&\big|\;\! \| (x -\lambda_{\iota} 1_M)_{t_{\iota}}\| - \| (x -\lambda 1_M)_{t_{\iota}}\|\;\! \big| +
\big|\;\! \| (x -\lambda 1_M)_{t_{\iota}}\| - \| (x -\lambda 1_M)_{t}\|\;\! \big| \\
\leq\;& |\lambda_{\iota} -\lambda | + \big|\;\! \| (x -\lambda 1_M)_{t_{\iota}}\| - \| (x -\lambda 1_M)_{t}\|\;\! \big|
\end{split}
\end{equation*}
and
\begin{equation*}
\begin{split}
&\lim\limits_{\iota} |\lambda_{\iota} -\lambda | =0\text{ plainly, while} \\
&\lim\limits_{\iota} \big|\;\! \| (x -\lambda 1_M)_{t_{\iota}}\| - \| (x -\lambda 1_M)_{t}\|\;\! \big| =0\text{ by
(\ref{cont}) in Proposition \ref{Glimm},}
\end{split}
\end{equation*}
we have $\lim\limits_{\iota} \big|\;\! \| (x -\lambda_{\iota} 1_M)_{t_{\iota}}\| - \| (x -\lambda 1_M)_{t}\|\;\! \big|
=0\;\!$.
\smallskip

Now we prove that
\begin{equation*}
X_{a ,b}\subset S\times \{ \lambda\in\mathbb{C} ; |\lambda |\leq \| a\| +\| b\| \}\;\! .
\end{equation*}
Indeed, for every $(t ,\lambda )\in X_{a ,b}$ we have
\begin{equation*}
\begin{split}
2\;\! |\lambda | -\| a\| -\| b\| \leq\;& (|\lambda | -\| a_t\| ) +(|\lambda | -\| b_t\| ) \\
\leq\;& \| a_t -\lambda 1_{M_t}\| +\| b_t -\lambda 1_{M_t}\|\! \overset{(t ,\lambda )\in X_{a ,b}}{=}\!\! f(t)\!\!
\overset{\rm by (ii)}{\leq}\!\! \| a\| +\| b\|\;\! ,
\end{split}
\end{equation*}
hence $|\lambda |\leq \| a\| +\| b\|\;\!$.
\smallskip
\smallskip

For (iv) :

Let $t\in \Omega$ be arbitrary.
By the density of $S$ in $\Omega\;\!$, there exists a net $(t_{\iota})_{\iota}$ in $S$ with
$t_{\iota}\longrightarrow t\;\!$. For every $\iota\;\!$,
\begin{itemize}
\item $f(t_{\iota})=\| \delta_{a_{t_{\iota}} ,b_{t_{\iota}}}\|$ because $t_{\iota}\in S$,
\item $\| \delta_{a_{t_{\iota}} ,b_{t_{\iota}}}\|
= \| a_{t_{\iota}} -\lambda_{\iota} 1_{\! M_{t_{\iota}}}\| +\| b_{t_{\iota}} -\lambda_{\iota} 1_{\! M_{t_{\iota}}}\|$
for some $\lambda_{\iota}\in \mathbb{C}\;\!$, by Proposition \ref{Glimm-factor}
(reporting that $M_t$ is a prime $C^*$-algebra) and Theorem \ref{prime}, or by Theorem \ref{halpern}
(reporting that $M_t$ is a primitive $C^*$-algebra) and Proposition \ref{primit}.
\end{itemize}
Thus, for every $\iota$ and an appropriate $\lambda_{\iota}\in \mathbb{C}$ we have
\begin{equation*}
f(t_{\iota})=
\| a_{t_{\iota}} -\lambda_{\iota} 1_{\! M_{t_{\iota}}}\| +\| b_{t_{\iota}} -\lambda_{\iota} 1_{\! M_{t_{\iota}}}\|
\Longleftrightarrow (t_{\iota} ,\lambda_{\iota})\in X_{a ,b}\;\! .
\end{equation*}
By (iii), $|\lambda_{\iota}|\leq \| a\| +\| b\|$ for all $\iota\;\!$, hence, by the compactness of the closed
complex disk of radius $\| a\| +\| b\|\;\!$, there exists a subnet of $(\lambda_{\iota})_{\iota}$
which converges to some $\lambda\in\mathbb{C}\;\!$. Passing to a subnet, we can assume
without loss of generality that $\lambda_{\iota}\longrightarrow \lambda\;\!$.
Therefore $(t_{\iota} ,\lambda_{\iota})\longrightarrow (t ,\lambda )$ and, by the closedness
of $X_{a ,b}\;\!$, we obtain that $(t ,\lambda )$ belongs to $X_{a ,b}\;\!$. Consequently,
$t$ is in the projection of $X_{a ,b}$ on the first component $\Omega\;\!$.

\end{proof}

Now we are able to prove the main result of this section, a formula for the norm of an inner
generalized derivation of an $AW^*$-algebra, extending the topics on pages 31-33
of the paper \cite{BHS} :

\begin{thm}\label{main}
Let $M$ be a non-zero $AW^*$-algebra, $Z$ its centre,  $\Omega$ the Gelfand spectrum of $Z$,
and $a\;\! ,b\in M$.
Then $:$
\begin{itemize}
\item[\rm (i)] There exists an element $z_{a ,b}\in Z$ satisfying
\begin{equation}\label{ineq}
\begin{split}
\| \delta_{a_t ,b_t}\| =\;& \min\limits_{z\in Z} \big( \| (\;\! a -z)_t\| +\| (\;\! b -z)_t\| \big) \\
\leq\;& \| (\;\! a -z_{a ,b})_t\| +\| (\;\! b -z_{a ,b})_t\| \\
\leq\;& \| \delta_{a ,b}\|\;\! ,\qquad t\in \Omega\;\! ,
\end{split}
\end{equation}
and, for some second category subset $S$ of $\Omega\;\!$,
\begin{equation}\label{2.cat}
\begin{split}
\| \delta_{a_t ,b_t}\| =\;& \min\limits_{z\in Z} \big( \| (\;\! a -z)_t\| +\| (\;\! b -z)_t\| \big) \\
=\;& \| (\;\! a -z_{a ,b})_t\| +\| (\;\! b -z_{a ,b})_t\| \\
\leq\;& \| \delta_{a ,b}\|\;\! ,\qquad t\in S\;\! .
\end{split}
\end{equation}
\item[\rm (ii)] For any $z_{a ,b}\in Z$, which satisfies {\rm (\ref{ineq})}, we have
\begin{equation}\label{norm-formula}
\begin{split}
\|\delta_{a ,b} \| =\;& \sup\limits_{t\in \Omega} \| \delta_{a_t ,b_t}\| \\
=\;& \sup\limits_{t\in \Omega} \min\limits_{z\in Z} \big( \| (\;\! a -z)_t\| +\| (\;\! b -z)_t\| \big) \\
=\;& \max\limits_{t\in \Omega} \big( \| (\;\! a -z_{a ,b})_t\| +\| (\;\! b -z_{a ,b})_t\| \big)\;\! .
\end{split}
\end{equation}
\end{itemize}
\end{thm}

\begin{proof}
Let $t\in \Omega$ be arbitrary. Since, by Proposition \ref{Glimm-factor}, $M_t$ is a prime $C^*$-algebra, 
according to Theorem \ref{prime} we have
\begin{equation}\label{pointwise}
\| \delta_{a_t ,b_t}\| = \min\limits_{z\in Z} \big( \| (\;\! a -z)_t\| +\| (\;\! b -z)_t\| \big)\;\! .
\end{equation}
Alternatively, since, by Theorem \ref{halpern}, $M_t$ is a primitive $C^*$-algebra, \\
Proposition \ref{primit} yields (\ref{pointwise}).

If $f$ and $X_{a ,b}$ are as in Lemma \ref{comp}, then, applying Theorem \ref{sel} to the
surjective projection map $X_{a ,b}\ni (t ,\lambda )\longmapsto t\in \Omega\;\!$, we obtain
a continous map
\medskip

\centerline{$\Omega\ni t\longmapsto \big( s_1(t)\;\! ,s_2(t)\big)\in X_{a ,b}$}
\medskip

\noindent such that $s_1(t)=t$ for all $t\in \Omega\;\!$.

Then $\Omega\ni t\longmapsto s_2(t)\in\mathbb{C}$ is a continuous function satisfying
\begin{equation*}
\big( t\;\! ,s_2(t)\big)\in X_{a ,b}\Longleftrightarrow f(t) =
\| a_t -s_2(t) 1_{M_t}\| +\| b_t -s_2(t) 1_{M_t}\| \;\! ,\quad t\in\Omega\;\! .
\end{equation*}
Let $z_{a ,b}$ be the element of $Z$, whose Gelfand transform is $s_2\;\!$. Then the
above equality can be written as follows :
\begin{equation}\label{f-z}
\begin{split}
f(t) =\;& \|\;\! a_t -(z_{a ,b})_t\| +\|\;\! b_t -(z_{a ,b})_t\| \\
=\;& \| (\;\! a -z_{a ,b})_t\| +\| (\;\! b -z_{a ,b})_t\| \;\! ,\quad t\in\Omega\;\! .
\end{split}
\end{equation}

Now, by (i) in Lemma \ref{comp}, there exists a second category subset $S$ of $\Omega$
such that $f(t) =\| \delta_{a_t ,b_t}\|$ for $t\in S$. Using (\ref{f-z}) and (ii) in Lemma \ref{isc},
we deduce that
\begin{equation}\label{onS}
\| (\;\! a -z_{a ,b})_t\| +\| (\;\! b -z_{a ,b})_t\| =\| \delta_{a_t ,b_t}\|\leq \| \delta_{a ,b}\|\;\! ,
\quad t\in S .
\end{equation}
Since $S$ is dense in $\Omega\;\!$, $\Omega\ni t\longmapsto \| \delta_{a_t ,b_t}\|$ is,
by (i) in Lemma \ref{isc}, lower semicontinuous,
and $\Omega\ni t\longmapsto \| (\;\! a -z_{a ,b})_t\| +\| (\;\! b -z_{a ,b})_t\|$
is, by (\ref{cont}) in Proposition \ref{Glimm}, a continuous function, (\ref{onS}) implies
\begin{equation}\label{everywhere}
\| \delta_{a_t ,b_t}\| \leq
\| (\;\! a -z_{a ,b})_t\| +\| (\;\! b -z_{a ,b})_t\| \leq \| \delta_{a ,b}\|\text{ for every }t\in \Omega\;\! .
\end{equation}

We conclude :
\begin{itemize}
\item (\ref{pointwise}) and (\ref{everywhere}) imply (\ref{ineq}) ;
\item (\ref{pointwise}) and (\ref{onS}) imply (\ref{2.cat}) ;
\item (\ref{ineq}), (ii) in Lemma \ref{isc} and (\ref{cont}) in Proposition \ref{Glimm}
imply (\ref{norm-formula}).
\end{itemize}

\end{proof}

We notice that in Theorem \ref{main} the element $z_{a ,b}\in Z$ is not necessarily uniquely determined
by (\ref{2.cat}) (see Example \ref{ex2}), differently as the function
\begin{equation*}
\Omega\ni t\longmapsto \| (\;\! a -z_{a ,b})_t\| +\| (\;\! b -z_{a ,b})_t\|\;\! ,
\end{equation*}
which is uniquely defined by (\ref{2.cat}). Indeed, two continuous functions, which are equal on
a second category, hence dense subset of $\Omega\;\!$, are equal everywhere.
\smallskip

(\ref{norm-formula}) is an "infinitesimal" formula for the norm of the inner generalized derivation
$\delta_{a ,b}\;\!$, that is a formula in terms of the "fibers" $M_t$ of the continuous $C^*$-algebra
bundle $\big( \Omega\;\! , (M\ni x\longmapsto x_t\in M_t)_{t\in\Omega}\;\! ,M\big)$.
It would be desirable to obtain also a formula in "finite terms", like formula (\ref{norm}) for the
norm of $\delta_a\;\!$. We can do this in general only "locally", that is on appropriately small pieces of
the centre $Z$ :

\begin{cor}\label{loc}
Let $M$ be a non-zero $AW^*$-algebra, $Z$ its centre, and $a\;\! ,b\in M$.
Let us call a {\it partition of unity in central projections of} $M$ any finite set $P\!$ of mutually
orthogonal non-zero projections in $Z$, such that $\sum\limits_{p\in P} p =1_M\;\!$.
Let $\mathcal{P}$ be the set of all partitions of unity in central projections of $M$.
Then $:$
\begin{itemize}
\item[\rm (i)] For every $z\in Z$ and $P\in\mathcal{P}$ we have
\begin{equation}\label{upper-est}
\| \delta_{a ,b}\|\leq
\max\limits_{p\in P} \big( \| (\;\! a -z)\;\! p\;\! \| +\| (\;\! b -z)\;\! p\;\! \| \big) .
\end{equation}
\item[\rm (ii)] There exists an element $z_{a ,b}\in Z$ such that, for each $\varepsilon >0$
and for an appropriate $P_{\varepsilon}\in\mathcal{P}$, we have
\begin{equation}\label{lower-est}
 \max\limits_{p\in P_{\varepsilon}} \big( \| (\;\! a -z_{a ,b})\;\! p\;\! \| +\| (\;\! b -z_{a ,b})\;\! p\;\! \| \big)
\leq \| \delta_{a ,b}\| +\varepsilon\;\! .
\end{equation}
\item[\rm (iii)] For $z_{a ,b}$ as in {\rm (ii)} there exists a sequence $(P_k)_{k\geq 1}$ in
$\mathcal{P}$ such that
\begin{equation*}
\| \delta_{a ,b}\| =\inf\limits_{k\geq 1}  \max\limits_{p\in P_k}
\big( \| (\;\! a -z_{a ,b})\;\! p\;\! \| +\| (\;\! b -z_{a ,b})\;\! p\;\! \| \big) .
\end{equation*}
In particular,
\begin{equation*}
\| \delta_{a ,b}\| =\inf\limits_{z\in Z} \inf\limits_{P\in \mathcal{P}} \max\limits_{p\in P}
\big( \| (\;\! a -z)\;\! p\;\! \| +\| (\;\! b -z)\;\! p\;\! \| \big) .
\end{equation*}
\end{itemize}
\end{cor}

\begin{proof}
For (i) :

For every $x\in M$ we have
\begin{equation*}
\begin{split}
\|\;\! \delta_{a ,b}(x)\| =\;& \|\;\! \delta_{a-z ,b-z}(x)\| =\max\limits_{p\in P} \|\;\! \delta_{a-z ,b-z}(x)\;\! p\;\! \| \\
=\;& \max\limits_{p\in P} \big\| (a-z)\;\! p\;\! x -x\;\! (b-z)\;\! p\big\| \\
\leq\;& \max\limits_{p\in P} \big( \| (\;\! a -z)\;\! p\;\! \| +\| (\;\! b -z)\;\! p\;\! \| \big) \| x\|
\end{split}
\end{equation*}
and (\ref{upper-est}) follows.
\smallskip

For (ii) :

Let $\Omega$ be the Gelfand spectrum of $Z$ and let $z_{a ,b}\in Z$ be an element satisfying
(\ref{ineq}) in Theorem \ref{main}. By the continuity of the functions \\
$\Omega\ni t\longmapsto \| (\;\! a -z_{a ,b})_t\|$ and $\Omega\ni t\longmapsto \| (\;\! b -z_{a ,b})_t\|$
(see (\ref{cont}) in Proposition \ref{Glimm}), every $t\in \Omega$ has a clopen neighbourhood $V_t$
such that
\begin{equation}\label{nbhd}
\| (\;\! a -z_{a ,b})_s\| +\| (\;\! b -z_{a ,b})_{s'}\| < \| \delta_{a ,b}\| +\varepsilon\;\! ,\quad s\;\! ,s' \in V_t\;\! .
\end{equation}
Since $\Omega$ is compact, the open cover $(V_t)_{t\in \Omega}$ of $\Omega$ has a finite subcover
$V_1\;\! , \cdots\;\! ,V_n$ and $(V_k\setminus\! \bigcup\limits_{1\leq j <k}\! V_j)_{1\leq k\leq n}$
will be a cover of $\Omega$ with mutually disjoint clopen sets.
Thus
\medskip

\centerline{$\mathcal{W}:=\big\{ V_k\setminus\! \bigcup\limits_{1\leq j <k}\! V_j :
V_k\setminus\! \bigcup\limits_{1\leq j <k}\! V_j\neq\emptyset\;\! , 1\leq k\leq n \big\}$}
\medskip

\noindent is a finite cover of $\Omega$ with mutually disjoint, non-empty clopen subsets, and it
is a refinement of $(V_t)_{t\in \Omega}\;\!$. Thus (\ref{nbhd}) implies
\begin{equation}\label{W}
\| (\;\! a -z_{a ,b})_s\| +\| (\;\! b -z_{a ,b})_{s'}\| < \| \delta_{a ,b}\| +\varepsilon\;\! ,\quad s\;\! ,s' \in W\;\! ,
W\in\mathcal{W}\;\! .
\end{equation}

Now let $p_W$ be, for every $W\in\mathcal{W}\;\!$, that element of $Z$, whose Gelfand transform
is the characteristic function of $W$. Then
\medskip

\centerline{$P_{\varepsilon}:=\{ p_W ; W\in \mathcal{W}\}$}
\medskip

\noindent is a partition of unity in central projections of $M$ and we have for every $p_W$
in $P_{\varepsilon}\;\!$,
\begin{equation*}
\begin{split}
\| (\;\! a -z_{a ,b})\;\! p\;\! \| +\| (\;\! b -z_{a ,b})\;\! p\;\! \|
\overset{\rm (\ref{sup})}{=} & \sup\limits_{s\;\! ,s' \in W}\big(
\| (\;\! a -z_{a ,b})_s\| +\| (\;\! b -z_{a ,b})_{s'}\| \\
\overset{\rm (\ref{W})}{\leq} & \| \delta_{a ,b}\| +\varepsilon\;\! .
\end{split}
\end{equation*}
In other words, (\ref{lower-est}) holds true.
\smallskip

Finally, (iii) is an immediate consequence of (i) and (ii).

\end{proof}

It would be desirable to have a formula for the norm of an inner generalized derivation
$\delta_{a ,b}$ in "global" terms, like formula (\ref{norm}) for the norm of an ordinary
derivation $\delta_a\;\!$. Such a formula would be
\begin{equation}
\| \delta_{a,b}\| =\min\limits_{z\in Z} ( \| a-z\| +\| b-z\| )\;\! . \tag{\ref{formula}}
\end{equation}
Since
\begin{equation*}
\| \delta_{a,b}\| \leq \| a-z\| +\| b-z\|\text{ for every }z\in Z
\end{equation*}
(by (\ref{upper-est}) in Corollary \ref{loc} with $P=\{ 1_M\}$), (\ref{formula}) is equivalent
with the existence of some $z_{a ,b}\in Z$ satisfying
\begin{equation}\label{formula-red}
\| a-z_{a ,b}\| +\| b-z_{a ,b}\| \leq \| \delta_{a,b}\|\;\! .
\end{equation}
According to (\ref{norm-formula}) in Theorem \ref{main}, (\ref{formula-red}) implies
\begin{equation*}
\| \delta_{a,b}\| =\max\limits_{t\in \Omega} \big( \| (\;\! a -z_{a ,b})_t\| +\| (\;\! b -z_{a ,b})_t\| \big)\;\! .
\end{equation*}
On the other hand, by Proposition \ref{Glimm} we have
\begin{equation*}
\| a-z_{a ,b}\| +\| b-z_{a ,b}\| =
\max\limits_{t ,t'\in \Omega} \big( \| (\;\! a -z_{a ,b})_t\| +\| (\;\! b -z_{a ,b})_{t'}\| \big)\;\! .
\end{equation*}
Consequently (\ref{formula-red}) implies
\begin{equation}\label{sups}
\begin{split}
&\max\limits_{t ,t'\in \Omega} \big( \| (\;\! a -z_{a ,b})_t\| +\| (\;\! b -z_{a ,b})_{t'}\| \big) \\
\leq\;& \max\limits_{t\in \Omega} \big( \| (\;\! a -z_{a ,b})_t\| +\| (\;\! b -z_{a ,b})_t\| \big) .
\end{split}
\end{equation}
But (\ref{sups}) is possible if and only if
\begin{equation}
\begin{split}
&\text{if }t_{\rm max}\in \Omega\text{ is a maximum point of} \\
&\Omega\ni t\longmapsto \| (\;\! a -z_{a ,b})_t\| +\| (\;\! b -z_{a ,b})_t\|\;\! , \\
&\text{then it is a maximum point of each one of} \\
&\Omega\ni t\longmapsto \| (\;\! a -z_{a ,b})_t\|\;\! ,\;
\Omega\ni t\longmapsto \| (\;\! b -z_{a ,b})_t\|\;\! .
\end{split}
\end{equation}
The if part is obvious and the only if part is easy to see. Indeed, if $t_{\rm max}$ would be no
maximum point of $\Omega\ni t\longmapsto \| (\;\! a -z_{a ,b})_t\|\;\!$, then it would exist
$t_0\in \Omega$ such that $\| (\;\! a -z_{a ,b})_{t_0}\| > \| (\;\! a -z_{a ,b})_{t_{\rm max}}\|$ and
we would have
\begin{equation*}
\begin{split}
&\max\limits_{t\in \Omega} \big( \| (\;\! a -z_{a ,b})_t\| +\| (\;\! b -z_{a ,b})_t\| \big) \\
=\;& \| (\;\! a -z_{a ,b}){t_{\rm max}}\| +\| (\;\! b -z_{a ,b}){t_{\rm max}}\| \\
<\;&  \| (\;\! a -z_{a ,b}){t_0}\| +\| (\;\! b -z_{a ,b}){t_{\rm max}}\| \\
\leq\;& \max\limits_{t ,t'\in \Omega} \big( \| (\;\! a -z_{a ,b})_t\| +\| (\;\! b -z_{a ,b})_{t'}\| \big) ,
\end{split}
\end{equation*}
in contradiction with (\ref{sups}). Similarly, if $t_{\rm max}$ would be no maximum point of
$\Omega\ni t\longmapsto \| (\;\! b -z_{a ,b})_t\|\;\!$, then (\ref{sups}) could not hold.
\smallskip

From the above discussion emerges the following

\begin{prop}\label{char}
Let $M$ be a non-zero $AW^*$-algebra, $Z$ its centre,  $\Omega$ the Gelfand spectrum of $Z$,
and $a\;\! ,b\in M$. Then the following statements are equivalent $:$
\begin{itemize}
\item[\rm (i)] We have
\begin{equation}
\| \delta_{a,b}\| =\min\limits_{z\in Z} ( \| a-z\| +\| b-z\| )\;\! . \tag{\ref{formula}}
\end{equation}
\item[\rm (ii)] There exists an element $z_{a ,b}\in Z$ satisfying
\begin{equation}
\begin{split}
\| \delta_{a_t ,b_t}\| =\;& \min\limits_{z\in Z} \big( \| (\;\! a -z)_t\| +\| (\;\! b -z)_t\| \big) \\
\leq\;& \| (\;\! a -z_{a ,b})_t\| +\| (\;\! b -z_{a ,b})_t\| \\
\leq\;& \| \delta_{a ,b}\|\;\! ,\qquad t\in \Omega\;\! ,
\end{split} \tag{\ref{ineq}}
\end{equation}
and such that the functions
\medskip

\centerline{$\Omega\ni t\longmapsto \| (\;\! a -z_{a ,b})_t\|$
and $\,\Omega\ni t\longmapsto \| (\;\! b -z_{a ,b})_t\|$}
\medskip

\noindent have a common maximum point.
\end{itemize}
\end{prop}
\smallskip

By Theorem \ref{main} there exists always some $z_{a ,b}\in Z$ satisfying (\ref{ineq}),
so formula (\ref{formula}) holds true whenever $a=b$ or $M$ is an $AW^*\!$-factor
(that is if $\Omega$ is a singleton).
However, (\ref{formula}) does not hold in general, as we will next see.
\smallskip

Let $M_2$ denote the $C^*$-algebra of all $2\times 2$ complex matrices, and
$1_{M_2}$ the unit $2\times 2$ matrix.
Let $a_{\lambda_1 ,\lambda_2}$ be a self-adjoint element of $M_2$ with spectrum
$\{\lambda_1 ,\lambda_2\}\;\! ,\lambda_1 <\lambda_2\;\! .$
We can take, for example,
\begin{equation*}
a_{\lambda_1 ,\lambda_2} =
\left( \begin{array}{cc} \lambda_1 & 0 \\ 0 & \lambda_2 \end{array}\right)\text{ or }\, a_{\lambda_1 ,\lambda_2} =
\left( \begin{array}{cc}
\displaystyle \frac{\lambda_1+\lambda_2}2 &\displaystyle  \frac{\lambda_1-\lambda_2}2 \\
\displaystyle \frac{\lambda_1-\lambda_2}2 &\displaystyle  \frac{\lambda_1+\lambda_2}2 \end{array}\right) .
\end{equation*}

For each $\lambda\in \mathbb{C}\;\!$, the spectrum of the normal matrix
$a_{\lambda_1 ,\lambda_2}\! -\lambda\;\! 1_{M_2}$ is
$\{ \lambda_1 -\lambda\;\! ,\lambda_2 -\lambda \}\;\!$.
Since the norm of a normal matrix is equal to its spectral radius, we have
\begin{equation}\label{C-R}
\begin{split}
\| a_{\lambda_1 ,\lambda_2}\! -\lambda\;\! 1_{M_2} \|
=\;& \max \{ |\lambda_1 -\lambda |\;\! , |\lambda_2 -\lambda | \} \\
\geq\;& \max \{ |\lambda_1 -{\rm Re}\;\! \lambda |\;\! , |\lambda_2 -{\rm Re}\;\! \lambda | \}
\end{split}
\end{equation}
and. for real $\lambda\;\!$,
\begin{equation}\label{R}
\| a_{\lambda_1 ,\lambda_2}\! -\lambda\;\! 1_{M_2} \|
= \left\{ \begin{array}{l}
\displaystyle\! \lambda_2 -\lambda\text{ for }\lambda\leq \frac{\lambda_1+\lambda_2}2\;\! , \\
\displaystyle\! \lambda -\lambda_1\text{ for }\lambda\geq \frac{\lambda_1+\lambda_2}2\;\! .
\end{array} \right.
\end{equation}

Now let $\lambda_1 <\lambda_2$ and $\mu_1 <\mu_2$ be real numbers, and,
$a_{\lambda_1 ,\lambda_2}\;\! , b_{\mu_1 ,\mu_2}$ self-adjoint $2\times 2$ matrices
with spectra $\{\lambda_1 ,\lambda_2\}$ and $\{\mu_1 ,\mu_2\}\;\!$, respectively.
Let us consider in the $C^*$-algebra $M:=M_2\oplus M_2$ the elements
\begin{equation*}
a:= a_{\lambda_1 ,\lambda_2}\! \oplus b_{\mu_1 ,\mu_2}\text{ and }\;\! b:=
b_{\mu_1 ,\mu_2}\! \oplus a_{\lambda_1 ,\lambda_2}\;\! .
\end{equation*}
The centre $Z$ of $M$ is $(\mathbb{C}\;\! 1_{M_2})\oplus (\mathbb{C}\;\! 1_{M_2})\;\!$,
its Gelfand spectrum $\Omega$ consists of the two elements
\begin{equation*}
\begin{split}
&t_1 :  (\mathbb{C}\;\! 1_{M_2})\oplus (\mathbb{C}\;\! 1_{M_2})\ni
\lambda\;\! 1_{M_2}\oplus \mu\;\! 1_{M_2}\longmapsto \lambda\;\! , \\
&t_2 :  (\mathbb{C}\;\! 1_{M_2})\oplus (\mathbb{C}\;\! 1_{M_2})\ni
\lambda\;\! 1_{M_2}\oplus \mu\;\! 1_{M_2}\longmapsto \mu\;\! ,
\end{split}
\end{equation*}
$[t_1]$ and $[t_2]$ are $0 \oplus M_2$ respectively
$M_2\oplus 0\;\!$, and $M_{t_1}\;\! ,M_{t_2}$ are
$M_2\oplus 0\;\!$, $0\oplus M_2\;\!$, respectively. We can identify both
$M_{t_1}$ and $M_{t_2}$ with $M_2\;\!$.

By (\ref{norm-formula}) in Theorem \ref{main} and (\ref{C-R}), we have
\begin{equation}\label{norm1}
\begin{split}
\|\delta_{a ,b}\| =\;& \max \big\{ \min\limits_{\lambda\in\mathbb{R}}\;\!
( \| a_{\lambda_1 ,\lambda_2} - \lambda\;\! 1_{M_2}\| +\| b_{\mu_1 ,\mu_2} - \lambda\;\! 1_{M_2}\| )\;\! , \\
&\hspace{11.5 mm}\min\limits_{\mu\in\mathbb{R}}\;\!
( \| b_{\mu_1 ,\mu_2} - \mu\;\! 1_{M_2}\| +\| a_{\lambda_1 ,\lambda_2} - \mu\;\! 1_{M_2}\| )\big\} \\
=\;& \min\limits_{\lambda\in\mathbb{R}}\;\!
( \| a_{\lambda_1 ,\lambda_2} - \lambda\;\! 1_{M_2}\| +\| b_{\mu_1 ,\mu_2} - \lambda\;\! 1_{M_2}\| )\;\! .
\end{split}
\end{equation}

On the other hand, for $z=\lambda\;\! 1_{M_2}\oplus \mu\;\! 1_{M_2}$ in the centre of $M$,
we have
\begin{equation}\label{norm2}
\begin{split}
\| a-z\| =\;& \max \big\{ \| a_{\lambda_1 ,\lambda_2} - \lambda\;\! 1_{M_2}\|\;\! ,
\| b_{\mu_1 ,\mu_2} - \mu\;\! 1_{M_2}\| \big\}\;\! , \\
\| b-z\| =\;& \max \big\{ \| b_{\mu_1 ,\mu_2} - \lambda\;\! 1_{M_2}\|\;\! ,
\| a_{\lambda_1 ,\lambda_2} - \mu\;\! 1_{M_2}\| \big\}\;\! ,
\end{split}
\end{equation}
hence
\begin{equation}\label{formula1}
\begin{split}
&\min\limits_{z\in Z}\;\! ( \| a-z\| +\| b-z\| ) \\
=\;& \min\limits_{\lambda , \mu\in \mathbb{R}}\! \big(
 \max \big\{ \| a_{\lambda_1 ,\lambda_2} - \lambda\;\! 1_{M_2}\|\;\! ,
\| b_{\mu_1 ,\mu_2} - \mu\;\! 1_{M_2}\| \big\} + \\
&\hspace{10.7 mm}\max \big\{ \| b_{\mu_1 ,\mu_2} - \lambda\;\! 1_{M_2}\|\;\! ,
\| a_{\lambda_1 ,\lambda_2} - \mu\;\! 1_{M_2}\| \big\} \big) .
\end{split}
\end{equation}

Using appropriate numerical values for $\lambda_1 <\lambda_2$ and $\mu_1 <\mu_2\;\!$, it is
possible to obtain examples with different particularities. First we produce an example in which
formula (\ref{formula}) does not hold.

\begin{ex}\label{ex1}
Let $a_{-1 ,1}\in M_2$ be a self-adjoint matrix with spectrum $\{ -1\;\! ,1\}\;\!$, and
$b_{-2 ,2}\in M_2$ a self-adjoint matrix with spectrum $\{ -2\;\! ,2\}\;\!$. By {\rm (\ref{R})} we have
for every $\lambda\in \mathbb{R}$
\begin{equation}\label{expl1}
\begin{split}
\| a_{-1 ,1}\! -\lambda\;\! 1_{M_2} \|
=\;& \left\{ \begin{array}{l}
\displaystyle\! 1 -\lambda\text{ for }\lambda\leq 0 \\
\displaystyle\! \lambda +1\text{ for }\lambda\geq 0
\end{array} \right\} \geq 1\;\! , \\
\| b_{-2 ,2}\! -\lambda\;\! 1_{M_2} \|
=\;& \left\{ \begin{array}{l}
\displaystyle\! 2 -\lambda\text{ for }\lambda\leq 0 \\
\displaystyle\! \lambda +2\text{ for }\lambda\geq 0
\end{array} \right\} \geq 2\;\! .
\end{split}
\end{equation}

Set
\smallskip

\centerline{$M:=M_2\oplus M_2\;\! ,\; a:=a_{-1 ,1}\oplus b_{-2 ,2}\;\! ,\; b:=b_{-2 ,2}\oplus a_{-1 ,1}\;\! .$}
\medskip

\noindent Using {\rm (\ref{norm1})} and {\rm (\ref{expl1})} we can compute the norm of $\delta_{a ,b}\;\! :$
\begin{equation*}
\begin{split}
\| \delta_{a ,b}\| =\;&\min\limits_{\lambda\in\mathbb{R}}\;\!
( \| a_{-1 ,1} - \lambda\;\! 1_{M_2}\| +\| b_{-2 ,2} - \lambda\;\! 1_{M_2}\| ) \\
=\;& \min \big\{\! \min\limits_{\lambda\leq 0}\;\! (1-\lambda +2-\lambda )\;\! ,
\min\limits_{\lambda\geq 0}\;\! (\lambda +1 +\lambda +2) \big\} =3\;\! .
\end{split}
\end{equation*}
On the other hand, using {\rm (\ref{expl1})} we obtain for every $\lambda\;\! ,\mu\in\mathbb{R}$
\begin{equation*}
\max \big\{ \| a_{-1 ,1} - \lambda\;\! 1_{M_2}\|\;\! ,
\| b_{-2 ,2} - \mu\;\! 1_{M_2}\| \big\} \geq \max \big\{ 1\;\! ,2\big\} =2\;\! ,
\end{equation*}
hence, according to {\rm (\ref{formula1})},
\begin{equation*}
\min\limits_{z\in Z}\;\! ( \| a-z\| +\| b-z\| ) \geq \min\limits_{\lambda , \mu\in \mathbb{R}}\! \big(
2+2 \big) =4\;\! .
\end{equation*}
We conclude that $\min\limits_{z\in Z}\;\! ( \| a-z\| +\| b-z\| ) \geq \| \delta_{a ,b}\| +1$ and
therefore formula {\rm (\ref{formula})} does not hold.
\end{ex}

In a second example formula (\ref{formula}) will hold true, but the minimum will be attained
at a unique $z_{a ,b}\in Z$, while there will be continuously many elements of $Z$ satisfying
(\ref{ineq}) in Proposition \ref{char} (and even (\ref{2.cat}) in Theorem \ref{main}).

\begin{ex}\label{ex2}
Let $a_{-1 ,1}\in M_2$ be a self-adjoint matrix with spectrum $\{ -1\;\! ,1\}\;\!$, and
$b_{-1 ,3}\in M_2$ a self-adjoint matrix with spectrum $\{ -1\;\! ,3\}\;\!$. By {\rm (\ref{R})} we have
for every $\lambda\in \mathbb{R}$
\begin{equation}\label{expl2}
\begin{split}
\| a_{-1 ,1}\! -\lambda\;\! 1_{M_2} \|
=\;& \left\{ \begin{array}{l}
\displaystyle\! 1 -\lambda\text{ for }\lambda\leq 0 \\
\displaystyle\! \lambda +1\text{ for }\lambda\geq 0
\end{array} \right\} \geq 1\;\! , \\
\| b_{-1 ,3}\! -\lambda\;\! 1_{M_2} \|
=\;& \left\{ \begin{array}{l}
\displaystyle\! 3 -\lambda\text{ for }\lambda\leq 1 \\
\displaystyle\! \lambda +1\text{ for }\lambda\geq 1
\end{array} \right\} \geq 2\;\! .
\end{split}
\end{equation}

Set
\smallskip

\centerline{$M:=M_2\oplus M_2\;\! ,\; a:=a_{-1 ,1}\oplus b_{-1 ,3}\;\! ,\; b:=b_{-1 ,3}\oplus a_{-1 ,1}\;\! .$}
\medskip

\noindent Using {\rm (\ref{norm1})} and {\rm (\ref{expl2})} we can compute the norm of $\delta_{a ,b}\;\! :$
\begin{equation*}
\begin{split}
\| \delta_{a ,b}\| =\;& \min\limits_{\lambda\in\mathbb{R}}\;\!
( \| a_{-1 ,1} - \lambda\;\! 1_{M_2}\| +\| b_{-1 ,3} - \lambda\;\! 1_{M_2}\| ) \\
=\;& \min \big\{\! \min\limits_{\lambda <0}\;\! (1-\lambda +3-\lambda )\;\! ,
\min\limits_{0\leq \lambda\leq 1}\;\! (\lambda +1 +3 -\lambda)\;\! , \\
&\hspace{4.85 cm} \min\limits_{\lambda >1}\;\! (\lambda +1 +\lambda +1) \big\} \\
=\;& \min \big\{ \min\limits_{\lambda <0}\;\! (4-2\;\! \lambda )\;\! ,4\;\! ,
\min\limits_{\lambda >1}\;\! (2\;\! \lambda +2) \big\}  =4\;\! .
\end{split}
\end{equation*}

We have also
\begin{equation*}
\begin{split}
\|\delta_{a_{t_1} ,b_{t_1}}\| =\;& \min\limits_{\lambda\in\mathbb{R}}\;\!
( \| a_{-1 ,1} - \lambda\;\! 1_{M_2}\| +\| b_{-1 ,3} - \lambda\;\! 1_{M_2}\| ) \\
=\;& \min \big\{ \min\limits_{\lambda <0}\;\! (4-2\;\! \lambda )\;\! ,4\;\! ,
\min\limits_{\lambda >1}\;\! (2\;\! \lambda +2) \big\} =4\;\! , \\
\|\delta_{a_{t_2} ,b_{t_2}}\| =\;& \min\limits_{\mu\in\mathbb{R}}\;\!
( \| b_{-1 ,3} - \mu\;\! 1_{M_2}\| +\| a_{-1 ,1} - \mu\;\! 1_{M_2}\| ) \\
=\;& \min \big\{ \min\limits_{\mu <0}\;\! (4-2\;\! \mu )\;\! ,4\;\! ,
\min\limits_{\mu >1}\;\! (2\;\! \mu +2) \big\} =4\;\! ,
\end{split}
\end{equation*}
hence $z_{a ,b}=\lambda_{a ,b}\;\! 1_{M_2}\oplus \mu_{a ,b}\;\! 1_{M_2}\in Z$ satisfies {\rm (\ref{ineq})}
if and only if both
\begin{equation*}
\begin{split}
&\| a_{-1 ,1} - \lambda_{a ,b}\;\! 1_{M_2}\| +\| b_{-1 ,3} - \lambda_{a ,b}\;\! 1_{M_2}\|\;\! , \\
&\| b_{-1 ,3} - \mu_{a ,b}\;\! 1_{M_2}\| +\| a_{-1 ,1} - \mu_{a ,b}\;\! 1_{M_2}\|
\end{split}
\end{equation*}
are equal to $4$ $($by the way, then $z_{a ,b}$ satisfies also {\rm (\ref{2.cat})} $\!\! )$. Since
\begin{equation*}
\begin{split}
&\; \| a_{-1 ,1} - \lambda\;\! 1_{M_2}\| +\| b_{-1 ,3} - \lambda\;\! 1_{M_2}\| \\
\overset{\rm (\ref{expl2})}{=}&
\left\{ \begin{array}{cl}
\displaystyle\! 4 -2\;\! \lambda &\text{ for }\lambda <0\;\! , \\
\displaystyle\! 4 &\text{ for }0\leq \lambda\leq 1\;\! , \\
\displaystyle\! 2\;\! \lambda +2 &\text{ for }\lambda >1\;\! ,
\end{array} \right.
\end{split}
\end{equation*}
this happens if and only if $0\leq \lambda\;\! ,\mu \leq 1\;\!$.

Finally we check, for which $z_{a ,b}=\lambda_{a ,b}\;\! 1_{M_2}\oplus \mu_{a ,b}\;\! 1_{M_2}\in Z$ can be
\begin{equation}\label{min}
\| a-z_{a ,b}\| +\| b-z_{a ,b}\| =\| \delta_{a,b}\| =4\;\! ,
\end{equation}
so that {\rm (\ref{formula})} holds with $z_{a ,b}$ a minimum point.

If $\lambda_{a ,b}<0$ then, according to {\rm (\ref{norm2})} and {\rm (\ref{expl2})}, we have
\begin{equation*}
\begin{split}
\| a-z_{a ,b}\| +\| b-z_{a ,b}\| =\;& \max \big\{ \| a_{-1 ,1} - \lambda_{a ,b}\;\! 1_{M_2}\|\;\! ,
\| b_{-1 ,3} - \mu_{a ,b}\;\! 1_{M_2}\| \big\} + \\
& \max \big\{ \| b_{-1 ,3} - \lambda_{a ,b}\;\! 1_{M_2}\|\;\! , \| a_{-1 ,1} - \mu_{a ,b}\;\! 1_{M_2}\| \big\} \\
\geq\;& \| a_{-1 ,1} - \lambda_{a ,b}\;\! 1_{M_2}\| + \| b_{-1 ,3} - \lambda_{a ,b}\;\! 1_{M_2}\| \\
=\;& 1-\lambda_{a ,b} +3-\lambda_{a ,b} >4\;\! .
\end{split}
\end{equation*}
Similar computations show that $\| a-z_{a ,b}\| +\| b-z_{a ,b}\| >4$ whenever \\ $\mu_{a ,b}<0$
or $\lambda_{a ,b}\;\! ,\mu_{a ,b}>1\;\!$.

Thus {\rm (\ref{min})} is possible only for $0\leq \lambda_{a ,b}\;\! ,\mu_{a ,b}\leq 1\;\!$.
Since for such $\lambda_{a ,b}\;\! ,\mu_{a ,b}$ we have
\smallskip

\centerline{$3-\mu_{a ,b}\geq \lambda_{a ,b}+1$ and $\, 3-\lambda_{a ,b}\geq \mu_{a ,b}+1\;\! ,$}
\medskip

\noindent using {\rm (\ref{norm2})} and {\rm (\ref{expl2})}, we deduce
\medskip

\hspace{1.5 cm}$\| a-z_{a ,b}\| +\| b-z_{a ,b}\|$
\smallskip

\hspace{1.1 cm}$= \max \big\{ \| a_{-1 ,1} - \lambda_{a ,b}\;\! 1_{M_2}\|\;\! ,
\| b_{-1 ,3} - \mu_{a ,b}\;\! 1_{M_2}\| \big\} +$
\smallskip

\hspace{1.5 cm}$\max \big\{ \| b_{-1 ,3} - \lambda_{a ,b}\;\! 1_{M_2}\|\;\! , \| a_{-1 ,1} - \mu_{a ,b}\;\! 1_{M_2}\| \big\}$
\smallskip

\hspace{1.1 cm}$=\max \big\{ \lambda_{a ,b}+1\;\! ,3-\mu_{a ,b} \big\} +
\max \big\{ 3-\lambda_{a ,b}\;\! ,\mu_{a ,b}+1 \big\}$
\smallskip

\hspace{1.1 cm}$=3-\mu_{a ,b} +3-\lambda_{a ,b}$
\smallskip

\hspace{1.1 cm}$=6 -\lambda_{a ,b} -\mu_{a ,b}\;\! .$
\medskip

\noindent Consequently {\rm (\ref{min})} holds true if and only if $\lambda_{a ,b} =\mu_{a ,b} =1\;\!$.

In other words, {\rm (\ref{formula})} holds true and the minimum is attained only at
$z_{a ,b}=1_{M_2}\oplus 1_{M_2}\;\!$.
\end{ex}

{\bf Problem.}
We have seen that (\ref{formula}) holds if $a=b$ or if $M$ is an $AW^*\!$-factor, but
Example \ref{ex2} shows that it can hold also in some cases in which $a\neq b$
and the centre of $M$ is not trivial. Proposition \ref{char} furnishes a characterization
of the cases when (\ref{formula}) holds true, but it would be interesting to obtain a
characterization not making use of the decomposition of $M$ in the continuous
bundle
\medskip

\centerline{$\big( \Omega\;\! , (M\ni x\longmapsto x_t\in M_t)_{t\in\Omega}\;\! ,M\big) .$}


{\small{
\providecommand{\bysame}{\leavevmode\hbox to3em{\hrulefill}\thinspace}

}}

\end{document}